\documentclass[11pt,reqno]{amsart}
\usepackage[utf8]{inputenc}
\usepackage{amsmath,amssymb,amsthm,mathtools}
\usepackage[margin=1in]{geometry}
\usepackage{enumitem}
\usepackage[T1]{fontenc}
\usepackage{etoolbox}
\usepackage{xcolor}
\usepackage{lmodern}

\numberwithin{equation}{section}

\usepackage[colorlinks=true,linkcolor=blue!60!black,citecolor=green!40!black,urlcolor=blue!60!black]{hyperref}

\newcommand{\rev}[1]{{\hypersetup{citecolor=red,linkcolor=red}\color{red}#1}}

\newenvironment{enzoblock}{}{}

\newtheorem{theorem}{Theorem}[section]
\newtheorem{lemma}[theorem]{Lemma}
\newtheorem{proposition}[theorem]{Proposition}
\newtheorem{corollary}[theorem]{Corollary}
\newtheorem{mainthm}{Theorem}
\newtheorem{maincor}{Corollary}

\theoremstyle{definition}
\newtheorem{definition}[theorem]{Definition}
\newtheorem{remark}[theorem]{Remark}

\newcommand{\R}{\mathbb{R}}
\newcommand{\C}{\mathbb{C}}
\newcommand{\D}{\mathbb{D}}
\newcommand{\N}{\mathbb{N}}
\newcommand{\Nz}{\mathbb{N}_0}
\newcommand{\dz}{\partial_z}
\newcommand{\dzb}{\partial_{\bar z}}

\newcommand{\Sym}{\mathrm{Sym}}
\newcommand{\dv}{\operatorname{div}}
\renewcommand{\d}{\textup{d}}

\newcommand{\ord}{\operatorname{ord}}
\newcommand{\Lip}{\operatorname{Lip}}
\renewcommand{\Re}{\operatorname{Re}}
\renewcommand{\Im}{\operatorname{Im}}
\newcommand{\cS}{\mathcal{S}}
\newcommand{\cU}{\mathcal{U}}
\newcommand{\cN}{\mathcal{N}}

\newcommand{\loc}{\mathrm{loc}}

\title[Free boundary structure in planar anisotropic segregation]{Free boundary structure in planar anisotropic segregation}

\author{Eugenio Montefusco}
\author{Vincenzo Nesi}
\author{Emanuele Spadaro}

\date{}

\begin{document}

\begin{abstract}
We study planar segregated configurations governed by an anisotropic and inhomogeneous elliptic operator $\dv(\sigma\nabla\,\cdot\,)$. We show that in isothermal coordinates the Hopf differential weighted by $\sqrt{\det\sigma}$ is a generalized analytic function, that is, a holomorphic function times a continuous nonvanishing factor.  
This yields, without monotonicity formulas, the local structure of the free boundary, the multiplicity formula $m=2+\ord$, with $\ord$ the order of vanishing of this differential, and, in isothermal coordinates, explicit asymptotic expansions at multiple points. Only the regularity of $\det\sigma$ plays a role: the anisotropy may be merely measurable. In particular, $\sqrt{\det\sigma}\in W^{1,p}_\loc$ for some $p>2$ suffices for the topological description. The results apply to minimizers and limits of minimizing competition systems.
\end{abstract}

\maketitle

\section{Introduction}\label{sec:intro}

We investigate the geometry of planar segregated configurations governed by an elliptic operator, with anisotropic and inhomogeneous coefficients. Our main result is that the local structure of the free boundary depends only upon the regularity of the determinant of the diffusion matrix: its anisotropic part may be merely measurable. More precisely, the condition $\sqrt{\det\sigma}\in W^{1,p}_\loc$, $p>2$, suffices to obtain, in suitable coordinates, the same local description as for the Laplacian, see \cite{LMNS}. This includes the classification of multiple points, the uniqueness of their asymptotic profiles and the equal-angle property.

\subsection{The variational problem}

Let $\Omega\subset\R^2\simeq\C$ be a bounded simply connected domain and let $\sigma\colon\Omega\to\Sym^{2\times 2}$ be measurable and uniformly elliptic:
\begin{equation}\label{eq:ellipticity}
 K^{-1}|\xi|^2\le \sigma(x)\xi\cdot\xi\le K|\xi|^2
 \qquad\text{for a.e. }x\in\Omega,\quad \forall\,\xi\in\R^2,
\end{equation}
for some $K\ge1$. A segregated configuration is a map $\mathbf U$ taking values in the metric space $\Sigma=\bigcup_{j=1}^\infty\{te_j:t\ge0\}\subset \ell^2$, endowed with its intrinsic length distance. Equivalently, the components $u_j:=\mathbf U\cdot e_j$ are nonnegative and have pairwise disjoint positivity sets. Writing $U=\sum_j u_j$, the energy is
\begin{equation}\label{eq:energy}
 E_\sigma(\mathbf U)=\sum_j\int_\Omega\sigma\nabla u_j\cdot\nabla u_j\,\d x
 =\int_\Omega\sigma\nabla U\cdot\nabla U\,\d x.
\end{equation}
This formulation is related to the theory of harmonic maps into singular spaces \cite{GS92,KS93} and to the variational theory of spatial segregation \cite{CTV05a,CTV05b}. For the geometry of the free boundary in the isotropic case we also refer to \cite{LM19,LM21}.

We work in the class $\cS_\sigma(\Omega)$ of segregated configurations (allowing also countably many components) satisfying the outer variational inequalities
\[
 \dv(\sigma\nabla u_j)\ge0,\qquad
 \dv\big(\sigma\nabla(2u_j-U)\big)\le0
 \qquad\text{in }\mathcal D'(\Omega)
\]
for every $j$ (Definition~\ref{def:class}). An important point is that these inequalities already imply local energy minimality. Under the regularity assumptions used in this paper, they also imply the inner stationarity identity needed for our complex-analytic argument (Proposition~\ref{prop:automatic}).

Strong competition provides a motivation. Consider the variational system
\begin{equation}\label{eq:system}
 -\dv(\sigma\nabla u_{j,\beta})=-\beta u_{j,\beta}
 \sum_{k\ne j}u_{k,\beta}^2,\qquad u_{j,\beta}\ge0,
 \qquad j=1,\ldots,N,
\end{equation}
associated with the energy
\[
 E_{\sigma,\beta}(\mathbf U)
 =\sum_j\int_\Omega\sigma\nabla u_j\cdot\nabla u_j\,\d x
 +\beta\sum_{j<k}\int_\Omega u_j^2u_k^2\,\d x.
\]
For admissible segregated boundary data on bounded Lipschitz domains, the minimizers converge strongly in $W^{1,2}$, as $\beta\to\infty$, to the unique minimizer of \eqref{eq:energy} under the segregation constraint (Appendix~\ref{app:gamma}). Thus our results apply directly to these limiting configurations. 

\subsection{Isothermal coordinates and Hopf differentials}

We separate anisotropy from inhomogeneity. In dimension two, writing
\begin{equation}\label{eq:decomposition}
 \sigma=a\,\tilde\sigma,\qquad
 a=\sqrt{\det\sigma},\qquad
 \tilde\sigma=\frac{\sigma}{\sqrt{\det\sigma}},\qquad
 \det\tilde\sigma=1,
\end{equation}
we may regard $\tilde\sigma$ as defining a measurable conformal structure on the domain and $a$ as a scalar weight. By the measurable Riemann mapping theorem \cite{Mor38,AB60,AIM09}, there is a $K$-quasiconformal homeomorphism $f$ that removes the anisotropy:
\[
 Df\,\sigma\,Df^T=J_f\sqrt{\det\sigma}\,I.
\]
Such changes of variables are classical in the theory of planar conductivities and the anisotropic Calder\'on problem \cite{AN01,AN03,ALP05}. In the isothermal coordinates $w=f(x)$, the configuration $V=U\circ f^{-1}$ has scalar diffusion coefficient
\begin{equation}\label{eq:alpha}
 \alpha=\sqrt{\det\sigma}\circ f^{-1}.
\end{equation}
In particular, only the scalar weight survives the change of coordinates, and local regularity of $a$ in $W^{1,p}$, $p>2$, implies that $\alpha\in W^{1,q}_\loc$ for some $q>2$ (Lemma~\ref{lem:composition}).

Holomorphic quadratic differentials are classical objects in the theory of harmonic maps and quasiconformal mappings \cite{Hop51}. 
 For the Laplacian, the Hopf differential $U_z^2$ of a segregated configuration is holomorphic, and its zeros determine the multiplicities of the junctions; this is the starting point of \cite{LMNS}. For a variable scalar weight, the natural replacement is the weighted Hopf differential
\begin{equation}\label{eq:G}
 Q=\alpha V_w^2,
\end{equation}
where $\partial_w=\frac12(\partial_{y_1}-i\partial_{y_2})$ for $w=y_1+iy_2$. Inner stationarity gives the first-order equation
\begin{equation}\label{eq:hopf-intro}
 \partial_{\bar w}Q=-\frac{\partial_w\alpha}{\alpha}|Q|
 =\Lambda Q,
 \qquad |\Lambda|\le\tfrac12|\nabla\log\alpha|.
\end{equation}
Here $\Lambda:=-\frac{\partial_w\alpha}{\alpha}\frac{\overline Q}{|Q|}$ on $\{Q\neq0\}$ and $\Lambda:=0$ on $\{Q=0\}$, so that $\Lambda\in L^q_\loc$ if $\alpha\in W^{1,q}_\loc$, $q>2$.
The similarity principle of Bers and Vekua \cite{BN54,Boj57,Vek62}, together with a bootstrap from the initial energy bound, gives the local factorization
\begin{equation}\label{eq:GeH}
 Q=e^sH,\qquad s\text{ H\"older continuous},\quad H\text{ holomorphic}.
\end{equation}
Unless $V$ is constant, $H$ is not identically zero. Hence the zeros of $Q$ are isolated; at every point the order $\ord(Q;w_0):=\ord(H;w_0)$ is a nonnegative integer, positive exactly at the zeros of $Q$, independent of the factorization.
The order in the original coordinates is $\ord_U(x_0):=\ord(Q;f(x_0))$; it is independent of the choice of isothermal chart, since any two such charts differ by a conformal change of variables.

The ensuing free-boundary analysis depends on this factorization rather than on monotonicity formulas. This is different from the real-variable techniques used to obtain regularity and uniform estimates for competing systems with variable Lipschitz coefficients (see, e.g., \cite{DT23}). Our argument concerns the segregated limit itself and is intrinsically planar.

\subsection{Main results}

For a configuration $U$, let $\cN_U=\{U=0\}$. The multiplicity $m_U(x_0)$ at a nodal point is the number of local positivity sectors incident to $x_0$, that is, the number of connected components of $\{U>0\}\cap D_r(x_0)$ having $x_0$ in their closure, for sufficiently small $r$. Several such sectors may carry the same species label. In the statements below the continuous representatives of the configurations are understood.

\begin{mainthm}\label{thm:main-iso}
Let $\Omega'\subset\C$ be a connected open set, let $\alpha\in W^{1,q}_\loc(\Omega')$ for some $q>2$, with $K^{-1}\le\alpha\le K$, and let $V\in\cS_{\alpha I}(\Omega')$ be nonconstant. Then:
\begin{enumerate}[label=\textup{(\roman*)}]
\item $V$ is locally Lipschitz, $Q=\alpha V_w^2\in W^{1,q}_\loc\cap C^{0,1-2/q}_\loc$, and locally $Q=e^sH$ as in \eqref{eq:GeH};
\item for every $w_0\in\cN_V$, $m_V(w_0)=2+\ord(Q;w_0)$;
\item if $Q(w_0)\neq0$, $w_0\in\cN_V$, then in a disc $D_r(w_0)$ exactly two distinct species $v_j,v_\ell$ are present, $v_\ell-v_j$ is $\alpha$-harmonic in $D_r(w_0)$ with nonvanishing gradient, and $\cN_V\cap D_r(w_0)=\{v_\ell=v_j\}$ is a $C^{1,1-2/q}$ arc; moreover the one-sided gradients of $v_\ell$ and $v_j$ from their positivity sets are nonzero and opposite on the arc;
\item if $Q(w_0)=0$, $w_0\in\cN_V$, $n=\ord(Q;w_0)\ge1$, then $w_0$ is isolated in $\{Q=0\}$, and for $r$ small $\cN_V\cap D_r(w_0)$ consists of exactly $n+2$ arcs from $w_0$ to $\partial D_r(w_0)$, $C^{1,1-2/q}$ away from $w_0$ and $C^1$ up to $w_0$, whose tangents at $w_0$ are equally spaced by $2\pi/(n+2)$;
\item for every $w_0\in\cN_V$, with $n=\ord(Q;w_0)$, there is $c\in\C\setminus\{0\}$ such that $V(w_0+\zeta)=\big|\Re\big(c\,\zeta^{\frac{n+2}{2}}\big)\big|+o\big(|\zeta|^{\frac{n+2}{2}}\big)$ as $\zeta\to0$.
\end{enumerate}
\end{mainthm}

Theorem~\ref{thm:main-iso} has three corollaries in the original variables; the first two clarify the geometric role of the two factors in \eqref{eq:decomposition}. When $\det\sigma$ is constant, the problem is exactly equivalent to the Laplacian problem by quasiconformal reparametrization; in particular, the genericity of triple junctions in the energy topology follows from \cite{LMNS} (Corollary~\ref{thm:A}). When $\sigma$ is Lipschitz, the isothermal chart is a local $C^{1,\gamma}$ diffeomorphism for every $\gamma<1$: the nodal arcs and the asymptotic expansion can then be described in the original coordinates, with the angles measured in the metric $\sigma(x_0)^{-1}$ (Corollary~\ref{thm:B}).

The third, Corollary~\ref{thm:C}, is the principal one: if
$\sigma$ is merely measurable and uniformly elliptic and $\sqrt{\det\sigma}\in W^{1,p}_\loc(\Omega)$ for some $p>2$, then the nodal set is locally a finite union of Jordan arcs, its multiple points are isolated, and
\[
 m_U(x_0)=2+\ord_U(x_0).
\]
The asymptotic profiles and equal-angle property hold in the isothermal coordinates.

If $\sigma$ takes two distinct isotropic values, the examples in Section~\ref{sec:sharpness} exhibit noninteger decay exponents of $|Q|$, failure of the integer-order multiplicity formula and even failure of Lipschitz regularity.

\section{Preliminaries}\label{sec:prelim}

This section collects some well-known tools from the theory of quasiconformal maps which are used in the reduction to isothermal coordinates. We add some details for the reader's convenience.

The main point is Lemma~\ref{lem:reduction}: there is a single quasiconformal map $f$, depending only on $\sigma$, which transforms the operator $\dv(\sigma\nabla\,\cdot\,)$ into $\dv(\alpha\nabla\,\cdot\,)$ with a scalar coefficient. Lemmas~\ref{lem:reg-f} and~\ref{lem:composition} describe how the regularity of $\sigma$, or only of $\det\sigma$, is transferred to $f$ and to $\alpha$. Section~\ref{sec:geometric} recalls the notion of geometric critical point of a $\sigma$-harmonic function, which is invariant under quasiconformal changes of variables and gives the structure of the free boundary for two species and every measurable $\sigma$ (Remark~\ref{rem:two-species}).

\subsection{Notation}
We identify $x=(x_1,x_2)\in\R^2$ with $z=x_1+ix_2$, and write $\dz=\frac12(\partial_1-i\partial_2)$, $\dzb=\frac12(\partial_1+i\partial_2)$; the same notation is used in the variable $w=y_1+iy_2$. For a real function $v$ one has $|\nabla v|^2=4|v_w|^2$ and
\[
v_w^2=\tfrac14\big(v_{y_1}^2-v_{y_2}^2-2i\,v_{y_1}v_{y_2}\big).
\]
A homeomorphism $f\in W^{1,2}_\loc$ is $K$-quasiconformal if $|Df|^2\le K J_f$ a.e.\ \rev{\cite{Ahl66}}, where $|\cdot|$ is the operator norm and $J_f=\det Df$. $D_r(w_0)$ is the open disc of radius $r$ centred at $w_0$.
For an open set $A$, $W^{1,2}_c(A)$ denotes the space of functions in $W^{1,2}(A)$ whose support is a compact subset of $A$, and $C^\infty_c(A)$ the analogous space of smooth functions.

\subsection{Reduction to isothermal coordinates}
For a symmetric matrix $\sigma$ satisfying \eqref{eq:ellipticity} set
\begin{equation}\label{eq:Gsigma}
G_\sigma:=\sqrt{\det\sigma}\,\sigma^{-1}=\frac{1}{\sqrt{\det\sigma}}\begin{pmatrix}\sigma_{22}&-\sigma_{12}\\-\sigma_{12}&\sigma_{11}\end{pmatrix},\qquad
\mu_\sigma:=\frac{\sigma_{22}-\sigma_{11}-2i\sigma_{12}}{\sigma_{11}+\sigma_{22}+2\sqrt{\det\sigma}} .
\end{equation}
$G_\sigma$ is symmetric with determinant one, its eigenvalues lie in $[K^{-1},K]$, and $|\mu_\sigma|\le(K-1)/(K+1)$; a solution of $f_{\bar z}=\mu_\sigma f_z$ satisfies $Df^TDf=J_f\,G_\sigma$ \cite[Part~II, Sect.~6.2]{BJS64}.

\begin{lemma}\label{lem:reduction}
Let $\sigma$ satisfy \eqref{eq:ellipticity}. There is a $K$-quasiconformal homeomorphism $f\colon\C\to\C$ such that
\begin{equation}\label{eq:f}
Df^T Df=J_f\,G_\sigma\quad\text{equivalently}\quad Df\,\sigma\,Df^T=J_f\sqrt{\det\sigma}\,I\qquad\text{a.e. in }\Omega .
\end{equation}
Moreover, $\alpha=\sqrt{\det\sigma}\circ f^{-1}$ satisfies $K^{-1}\le\alpha\le K$, and if $u\in W^{1,2}_\loc(\Omega)$, then $v=u\circ f^{-1}\in W^{1,2}_\loc(f(\Omega))$, $E_\sigma(u)=E_\alpha(v)$, and $\dv(\sigma\nabla u)\ge0$ (resp.\ $=0$, $\le0$) in $\Omega$ if and only if $\dv(\alpha\nabla v)\ge0$ (resp.\ $=0$, $\le0$) in $f(\Omega)$.
\end{lemma}

\begin{proof}
For measurable $\sigma$ this is \cite[Lemma~3.1]{ALP05}: extend $\mu_\sigma$ by $0$ outside $\Omega$ and solve the Beltrami equation \cite[Part~II, Ch.~6, Appendix]{BJS64}; $f$ is $K$-quasiconformal because the eigenvalues of $G_\sigma$ lie in $[K^{-1},K]$. Since $f$ and $f^{-1}$ preserve $W^{1,2}_\loc$ and satisfy the chain rule and the change of variables formula \cite[Part~II, Ch.~6, Appendix, Lemma~8 and Thm.~3]{BJS64}, for $\varphi\in W^{1,2}_c(\Omega)$ and $\psi=\varphi\circ f^{-1}\in W^{1,2}_c(f(\Omega))$, \eqref{eq:f} gives
\[
\int_\Omega\sigma\nabla u\cdot\nabla\varphi\,\d x=\int_\Omega J_f\sqrt{\det\sigma}\,(\nabla v\cdot\nabla\psi)\circ f\,\d x=\int_{f(\Omega)}\alpha\,\nabla v\cdot\nabla\psi\,\d y;
\]
the same computation with $\varphi=u$ gives $E_\sigma(u)=E_\alpha(v)$, and since $\psi\ge0$ exactly when $\varphi\ge0$, the inequalities correspond.
\end{proof}

The map $f$ is unique up to post-composition with a conformal map, which leaves all the statements below unchanged. The following regularity for the quasiconformal map $f$ holds true.

\begin{lemma}\label{lem:reg-f}
If $\sigma\in C^{0,\gamma}_\loc(\Omega)$ for some $\gamma\in(0,1)$, then $f\in C^{1,\gamma}_\loc(\Omega)$ and $J_f>0$ in $\Omega$; hence $f\colon\Omega\to f(\Omega)$ is a $C^{1,\gamma}$ diffeomorphism. If $\sigma\in W^{1,p}_\loc(\Omega)$, $p>2$, then $f\in W^{2,p}_\loc(\Omega)$ and $\alpha\in W^{1,p}_\loc(f(\Omega))$; if $\sigma\in W^{1,\infty}_\loc(\Omega)$, then $\alpha\in W^{1,\infty}_\loc(f(\Omega))$.
\end{lemma}

\begin{proof}
Since $\mu_\sigma$ is a smooth function of the entries of $\sigma$ on the set of $K$-elliptic matrices, it has the same regularity as $\sigma$. Since $f\in W^{1,2}_\loc$ solves $f_{\bar z}=\mu_\sigma f_z$, if $\mu_\sigma\in C^{0,\gamma}_\loc$ then $f\in C^{1,\gamma}_\loc(\Omega)$ \cite[Ch.~II, Thm.~2.4]{Vek62}, \cite[Thm.~15.6.2]{AIM09}, and $J_f>0$ because $f$ is injective \cite[Ch.~II, Thm.~2.9]{Vek62}. If $\sigma\in W^{1,p}_\loc$, $p>2$, then $\sigma$ is also Hölder continuous, and $f\in W^{2,p}_\loc(\Omega)$ \cite[Ch.~II, Thm.~2.5]{Vek62}. The inverse is then a $C^{1,\gamma}$ diffeomorphism, and $\alpha=\sqrt{\det\sigma}\circ f^{-1}$ is a composition of a $W^{1,p}$ (resp.\ Lipschitz) function with a $C^1$ diffeomorphism.
\end{proof}

We are going to use also the following higher integrability result.

\begin{lemma}\label{lem:composition}
Let $a\in W^{1,p}_\loc(\Omega)$, $p>2$, and let $f$ be $K$-quasiconformal. Then $a\circ f^{-1}\in W^{1,q}_\loc(f(\Omega))$ for some $q=q(K,p)>2$.
\end{lemma}

\begin{proof}
This is \cite[Part~II, Ch.~6, Appendix, Lemma~8]{BJS64} applied to the quasiconformal map $f^{-1}$ \cite[ibid., Thm.~3]{BJS64}; it gives $q=pp_0/(p+p_0-2)$, where $p_0>2$ depends only on $K$ and $Df^{-1}\in L^{p_0}_\loc$ \cite{Boj57}.
\end{proof}

\begin{enzoblock}
\subsection{Geometric critical points}\label{sec:geometric}
A $\sigma$-harmonic function need not be differentiable, and the classical notion of critical point has to be replaced by a notion which is invariant under quasiconformal changes of variables. This is the notion of geometric critical point, introduced by Alessandrini and Magnanini \cite{AM94}. It rests on Stoilow's factorization of quasiregular mappings \cite{Sto38}.

\begin{lemma}[{\cite[Thm.~2.1]{AM94}}]\label{lem:stoilow}
Let $\sigma$ satisfy \eqref{eq:ellipticity}, let $A\subset\Omega$ be a simply connected proper subdomain of $\C$ and let $u\in W^{1,2}_\loc(A)$ be a nonconstant solution of $\dv(\sigma\nabla u)=0$ in $A$. Then there exist a $K$-quasiconformal homeomorphism $\chi$ of $A$ onto $\D$ and a harmonic function $h$ in $\D$ such that
\begin{equation}\label{eq:stoilow}
u=h\circ\chi\qquad\text{in }A .
\end{equation}
\end{lemma}

\begin{definition}[{\cite[Defs.~2.3--2.4]{AM94}}]\label{def:geometric}
Let $u$, $\chi$ and $h$ be as in Lemma~\ref{lem:stoilow}. A point $x_0\in A$ is a \emph{geometric critical point} of $u$ if $\nabla h(\chi(x_0))=0$. The \emph{geometric index} of $u$ at $x_0$ is the nonnegative integer
\[
I(x_0,u):=\ord\big(\partial_w h;\chi(x_0)\big) ,
\]
the order of vanishing at $\chi(x_0)$ of the holomorphic function $\partial_wh$, positive exactly at the geometric critical points.
\end{definition}

\begin{lemma}\label{lem:geometric}
Let $u$ be as in Lemma~\ref{lem:stoilow} and $x_0\in A$, $I=I(x_0,u)$.
\begin{enumerate}[label=\textup{(\roman*)}]
\item The geometric critical points of $u$ are isolated.
\item There is a neighbourhood $D$ of $x_0$ in which the level set $\{u=u(x_0)\}$ consists of $I+1$ simple arcs through $x_0$, whose pairwise intersection is $\{x_0\}$; in particular $\{u\neq u(x_0)\}\cap D$ has exactly $2(I+1)$ connected components having $x_0$ in their closure, on which $u-u(x_0)$ has alternating signs. Consequently $I(x_0,u)$ does not depend on the choice of $\chi$ and $h$ in \eqref{eq:stoilow}.
\item If $\sigma$ is locally Lipschitz near $x_0$, then $x_0$ is a geometric critical point if and only if $\nabla u(x_0)=0$, and $I(x_0,u)$ is its classical multiplicity, i.e., minus the index of the gradient vector field at a critical point (\cite{AM92}).
\end{enumerate}
\end{lemma}

\begin{proof}
(i) holds because the critical points of the nonconstant harmonic function $h$ are isolated and $\chi$ is a homeomorphism. (ii) Near $\chi(x_0)$, $h-h(\chi(x_0))$ is the real part of a holomorphic function vanishing of order $I+1$, so its zero set consists of $I+1$ analytic arcs crossing at $\chi(x_0)$; we transport this picture by the homeomorphism $\chi^{-1}$ \cite[Lemma~2.5]{AM94}. The number of arcs is a topological invariant of $u$, whence the independence of the representation. (iii) is \cite[Remark after Lemma~2.5]{AM94}, which relies on \cite[Lemma~3.1]{AM92}.
\end{proof}

\begin{remark}
The regularity assumption on the coefficient in Lemma~\ref{lem:geometric}(iii) cannot be replaced by mere differentiability of the solution. For example, take $f(x)=|x|x$, a quasiconformal homeomorphism of the plane, and define $\sigma=J_f(Df)^{-1}(Df)^{-T}$ a.e. Then $\det\sigma=1$, $\sigma$ is uniformly elliptic, and $u(x)=\Re f(x)=|x|x_1$ is $\sigma$-harmonic by Lemma~\ref{lem:reduction}. Although $u\in C^1$ and $\nabla u(0)=0$, its geometric index at the origin is zero.
\end{remark}

\begin{remark}[Two segregated domains]\label{rem:two-species}
Let $\Omega$ be connected and let $U=u_1+u_2$ be a segregated configuration with two components satisfying the inequalities \eqref{eq:ineq} below. Then $u:=u_1-u_2$ satisfies $\dv(\sigma\nabla u)\le0$ and $\dv(\sigma\nabla(-u))\le0$, so it is $\sigma$-harmonic, and, provided both components are nontrivial, nonconstant; moreover $U=|u|$, $\cN_U=\{u=0\}$. By Lemma~\ref{lem:geometric}, for \emph{every} measurable $\sigma$ satisfying \eqref{eq:ellipticity}, without any stationarity assumption and without any regularity of $\det\sigma$:
\begin{equation}\label{eq:index-two}
m_U(x_0)=2+2\,I(x_0,u)\qquad\text{for every }x_0\in\cN_U,
\end{equation}
the points of multiplicity $\ge4$ are isolated, and $\cN_U$ is a locally finite union of Jordan arcs. The regularity assumption on $\det\sigma$ in our main theorem is used for configurations with arbitrarily many species and to compute $I(x_0,u)$ from the weighted Hopf differential $Q$; compare with Section~\ref{sec:sharpness}.
\end{remark}
\end{enzoblock}

\section{Segregated configurations}\label{sec:class}

In this section we define the class of configurations studied in the paper and check that it behaves well under the reduction of Lemma~\ref{lem:reduction}. The definition has two parts, corresponding to the two kinds of variations described in the Introduction. On one side the differential inequalities \eqref{eq:ineq} encode the outer variations.
On the other side the stationarity condition \eqref{eq:stationarity} encodes the inner variations. It is stated in isothermal coordinates, where the coefficient is scalar; this is not only a matter of convenience, since for a merely measurable $\sigma$ the derivative of $E_\sigma$ along a deformation of the domain involves the derivative of $\sigma$, which does not exist, while in isothermal coordinates only the derivative of $\alpha=\sqrt{\det\sigma}\circ f^{-1}$ appears. When $\det\sigma$ is constant, $\alpha$ is constant and no regularity at all is needed.

\begin{definition}[Segregated $\sigma$-configurations]\label{def:class}
$\cS_\sigma(\Omega)$ is the set of $U=\sum_{j\in\mathcal J}u_j$, with $\mathcal J$ finite or countable, such that $u_j\in W^{1,2}_\loc(\Omega)$, $u_j\ge0$, $u_j\not\equiv0$, $u_ju_k=0$ a.e.\ for $j\neq k$, $U\in W^{1,2}_\loc(\Omega)$, and for every $j$
\begin{equation}\label{eq:ineq}
\dv(\sigma\nabla u_j)\ge0,\qquad \dv\big(\sigma\nabla(u_j-\textstyle\sum_{k\ne j}u_k)\big)\le0\qquad\text{in }\mathcal D'(\Omega).
\end{equation}
\end{definition}

The outer inequalities are the common-diffusion, zero-reaction version of those appearing in the segregation literature \cite{CTV05a,CTV05b}; for $\sigma=I$ and finitely many nontrivial components they define the class used in \cite{LMNS}. Note that $\sum_{k\ne j}u_k=U-u_j$ and $|\nabla U|^2=\sum_j|\nabla u_j|^2$ a.e.

\begin{definition}[Stationary $\sigma$-configurations]\label{def:stationary}
Let $f$ be as in Lemma~\ref{lem:reduction}, 
$\alpha$ as in \eqref{eq:alpha} and $V=U\circ f^{-1}$. We say that $U\in\cS_\sigma(\Omega)$ is \emph{stationary}, and write $U\in\cS^*_\sigma(\Omega)$, if $\alpha\in W^{1,1}_\loc(f(\Omega))$,
\begin{equation}\label{eq:H}
|\nabla V|^2\,\nabla\alpha\in L^1_\loc(f(\Omega)),\tag{H}
\end{equation}
and for every $X\in C^\infty_c(f(\Omega);\R^2)$
\begin{equation}\label{eq:stationarity}
\int_{f(\Omega)}\Big[\alpha\big(|\nabla V|^2\dv X-2\nabla V\cdot DX\,\nabla V\big)+(X\cdot\nabla\alpha)\,|\nabla V|^2\Big]\d y=0.
\end{equation}
\end{definition}

We outline some sufficient conditions for \eqref{eq:H} to hold.
\begin{itemize}
 \item If $\det\sigma$ is constant, or if $\sigma$ is Lipschitz, then by Lemma~\ref{lem:reg-f}  $\alpha$ is Lipschitz and \eqref{eq:H} is automatic.
 \item If $\alpha\in W^{1,q}_\loc$ with $q>2$ (see Proposition~\ref{prop:automatic}).
 \end{itemize}

In both cases the left-hand side of \eqref{eq:stationarity} is $\frac{d}{dt}\big|_{t=0}E_\alpha(V\circ\Phi_t^{-1})$, $\Phi_t(y)=y+tX(y)$: indeed, changing variables $y=\Phi_t(z)$,
\[
E_\alpha(V\circ\Phi_t^{-1})=\int\alpha(\Phi_t(z))\,\big|D\Phi_t^{-T}\nabla V\big|^2\det D\Phi_t\,dz,
\]
and $D\Phi_t^{-T}=I-tDX^T+o(t)$, $\det D\Phi_t=1+t\dv X+o(t)$. Since $f$ is unique up to conformal maps and $E_\alpha$ is conformally invariant, the definition does not depend on the choice of $f$.

\begin{lemma}\label{lem:minimizers}
Let $\Omega$ be a bounded Lipschitz domain and let $g_1,\dots,g_N\in H^{1/2}(\partial\Omega)$, $g_j\ge0$, $g_jg_k=0$, and let $U$ minimize $E_\sigma$ among segregated $N$-tuples with $u_j=g_j$ on $\partial\Omega$. Then $U$ satisfies \eqref{eq:ineq} and
\begin{equation}\label{eq:outer}
\int_\Omega\sigma\nabla u_j\cdot\nabla\big(\eta(u_j)\varphi\big)\,\d x=0\qquad\forall\varphi\in C^\infty_c(\Omega),\ \eta\in\Lip(\R),\ \eta(0)=0 .
\end{equation}
If $\alpha$ is Lipschitz, $U\in\cS^*_\sigma(\Omega)$. If $\alpha\in W^{1,q}_\loc$, $q>2$, stationarity follows without an additional integrability condition from Proposition~\ref{prop:automatic}.
\end{lemma}

\begin{proof}
Existence follows from the direct method: the constraint is closed under a.e.\ convergence; uniqueness is proved in Appendix~\ref{app:gamma} and is not needed here. A component with $g_j\equiv0$ vanishes identically (replacing it by $0$ lowers the energy) and is discarded.

The inequalities \eqref{eq:ineq} are proved by one-sided variations, as for $\sigma=I$ (see \cite{LMNS} and the references therein); the argument uses only the variational structure and the symmetry of $\sigma$.

Fix $j$, $\varphi\in C^\infty_c(\Omega)$ with $\varphi\ge0$, and $t>0$. Recall that $w^+\in W^{1,2}_\loc$ with $\nabla w^+=\chi_{\{w>0\}}\nabla w$ for $w\in W^{1,2}_\loc$, and that $E_\sigma(U)=\sum_k\int_\Omega\sigma\nabla u_k\cdot\nabla u_k\,\d x$ because the supports are disjoint.
Replace $u_j$ by $(u_j-t\varphi)^+$ and leave the other components unchanged. The new $N$-tuple is admissible: its $j$-th component is nonnegative, vanishes where $u_j$ does, and coincides with $u_j$ near $\partial\Omega$. Writing $A_t=\{u_j>t\varphi\}$, minimality gives
\[
0\le\int_{A_t}\sigma\nabla(u_j-t\varphi)\cdot\nabla(u_j-t\varphi)\,\d x-\int_\Omega\sigma\nabla u_j\cdot\nabla u_j\,\d x\le-2t\int_{A_t}\sigma\nabla u_j\cdot\nabla\varphi\,\d x+t^2\int_\Omega\sigma\nabla\varphi\cdot\nabla\varphi\,\d x .
\]
As $t\to0^+$, $\chi_{A_t}\to\chi_{\{u_j>0\}}$ a.e., and $\nabla u_j=0$ a.e.\ on $\{u_j=0\}$; dividing by $t$ and using dominated convergence, $\int_\Omega\sigma\nabla u_j\cdot\nabla\varphi\,\d x\le0$, that is $\dv(\sigma\nabla u_j)\ge0$.

Let $\hat u_j:=u_j-\sum_{k\neq j}u_k$, and replace
\[
u_j\mapsto(\hat u_j+t\varphi)^+,\qquad u_k\mapsto(u_k-t\varphi)^+\quad(k\neq j).
\]
On $\{u_k>0\}$, $k\ne j$, one has $\hat u_j+t\varphi=t\varphi-u_k$, so the new $j$-th and $k$-th components are $(t\varphi-u_k)^+$ and $(u_k-t\varphi)^+$, which have disjoint supports; on $\{u_k=0\ \forall k\neq j\}$ the new components other than the $j$-th vanish. Hence the new $N$-tuple is segregated, nonnegative, with the same boundary data, and its sum is $|\hat u_j+t\varphi|$, while $U=|\hat u_j|$. Since $\nabla|w|=\pm\nabla w$ a.e., minimality gives
\[
0\le\int_\Omega\sigma\nabla(\hat u_j+t\varphi)\cdot\nabla(\hat u_j+t\varphi)\,\d x-\int_\Omega\sigma\nabla\hat u_j\cdot\nabla\hat u_j\,\d x=2t\int_\Omega\sigma\nabla\hat u_j\cdot\nabla\varphi\,\d x+t^2\int_\Omega\sigma\nabla\varphi\cdot\nabla\varphi\,\d x .
\]
Dividing by $t$ and letting $t\to0^+$, $\int_\Omega\sigma\nabla\hat u_j\cdot\nabla\varphi\,\d x\ge0$, that is $\dv(\sigma\nabla\hat u_j)\le0$, which is the second inequality in \eqref{eq:ineq}.

The family $u_j\mapsto u_j+t\eta(u_j)\varphi$ preserves the constraint and the boundary data for $|t|$ small, whence \eqref{eq:outer}. For inner variations, $V\circ\Phi_t^{-1}\circ f$ is an admissible competitor in $\Omega$ and $E_\sigma(V\circ\Phi_t^{-1}\circ f)=E_\alpha(V\circ\Phi_t^{-1})$ by Lemma~\ref{lem:reduction}, so $t=0$ is a minimum point of $t\mapsto E_\alpha(V\circ\Phi_t^{-1})$. For a locally Lipschitz weight, or under the indicated higher gradient integrability, its derivative exists and is given by \eqref{eq:stationarity}: the only delicate term is $t^{-1}(\alpha\circ\Phi_t-\alpha)$, which converges to $X\cdot\nabla\alpha$ in $L^\infty$-weak$^*$ if $\alpha$ is Lipschitz, and in $L^q_\loc$ if $\alpha\in W^{1,q}_\loc$; it is paired with $|\nabla V|^2\in L^1$, resp.\ $L^{q'}_\loc$. Proposition~\ref{prop:automatic} below establishes the needed integrability by approximation when $\alpha\in W^{1,q}_\loc$.
\end{proof}

\begin{remark}\label{rem:systems}
In Appendix~\ref{app:gamma} we show that, for every measurable $\sigma$ satisfying \eqref{eq:ellipticity} and every boundary datum as in Lemma~\ref{lem:minimizers}, the minimizer is unique (Proposition~\ref{prop:uniqueness}), and that it is the strong $W^{1,2}$ limit of the minimizers of the energies $E_{\sigma,\beta}$ associated with the variational system \eqref{eq:system} (Proposition~\ref{prop:gamma}). 
In particular the main results apply to these limits under the stated Sobolev regularity of the scalar weight, by Proposition~\ref{prop:automatic}.
\end{remark}

\section{The Hopf equation}\label{sec:hopf}

In this section the stationarity condition is turned into a first order equation for the weighted Hopf differential $Q=\alpha V_w^2$, and this equation is used to prove the regularity of $V$. The computation is the classical one for harmonic maps: the inner variations of the energy are governed by the energy--momentum tensor $T$, whose two independent entries form a single complex function, and the equation $\dv T=0$ is the Cauchy--Riemann equation for this function. Here the coefficient $\alpha$ does not move with the domain, so that $\dv T$ does not vanish but equals $|\nabla V|^2\nabla\alpha$. The resulting equation $\partial_{\bar w}Q=\Lambda Q$ is linear in $Q$, with a potential $\Lambda$ whose size is controlled by $|\nabla\log\alpha|$ and does not depend on $V$. The theory of generalized analytic functions of Bers and Vekua then applies: starting only from $Q\in L^1_\loc$, local Cauchy transform estimates and a short bootstrap yield a continuous, locally bounded $Q$.
 This gives the Lipschitz regularity of $V$ in isothermal coordinates. Moreover, $Q$ is a holomorphic function multiplied by a continuous nonvanishing factor, so that the order of vanishing of $Q$ at each point is a well defined integer; this integer will turn out to be the multiplicity minus two.

From now on, and until the end of Section~\ref{sec:structure}, we work in isothermal coordinates. We fix an open set $\Omega'\subset\C$, a scalar coefficient
\begin{equation}\label{eq:alpha-hyp}
	\alpha\in W^{1,q}_\loc(\Omega'),\quad q>2,\qquad K^{-1}\le\alpha\le K,
\end{equation}
and a stationary configuration $V\in\cS^*_{\alpha I}(\Omega')$, that is, \eqref{eq:ineq} with $\sigma=\alpha I$, \eqref{eq:H} and \eqref{eq:stationarity}. Note that $\alpha$ is continuous, $\alpha\in C^{0,1-2/q}_\loc$.

\begin{proposition}\label{prop:hopf}
The weighted Hopf differential $Q=\alpha V_w^2\in L^1_\loc(\Omega')$ satisfies
\begin{equation}\label{eq:hopf}
\partial_{\bar w}Q=-(\partial_w\alpha)\,|V_w|^2=-\frac{\partial_w\alpha}{\alpha}\,|Q|\qquad\text{in }\mathcal D'(\Omega').
\end{equation}
Equivalently, $\partial_{\bar w}Q=\Lambda Q$, where $\Lambda:=-\dfrac{\partial_w\alpha}{\alpha}\dfrac{\overline Q}{|Q|}$ on $\{Q\neq0\}$ and $\Lambda:=0$ on $\{Q=0\}$; in particular $|\Lambda|\le\frac12|\nabla\log\alpha|\in L^q_\loc(\Omega')$.
\end{proposition}

\begin{proof}
Write \eqref{eq:stationarity} as $\int T:DX\,\d y=-\int(X\cdot\nabla\alpha)|\nabla V|^2\d y$, with the symmetric tensor $$T=\alpha\big(|\nabla V|^2I-2\nabla V\otimes\nabla V\big),$$ i.e.\ $\dv T=|\nabla V|^2\nabla\alpha$ in $\mathcal D'$. In terms of $Q=\frac\alpha4(V_1-iV_2)^2$ ($V_i=\partial_{y_i}V$) one has
\[
T_{11}=-T_{22}=-4\Re Q,\qquad T_{12}=T_{21}=4\Im Q,
\]
and therefore
\begin{gather*}
(\dv T)_1=-4\big(\partial_1\Re Q-\partial_2\Im Q\big)=-8\Re\partial_{\bar w}Q,\\
(\dv T)_2=4\big(\partial_1\Im Q+\partial_2\Re Q\big)=8\Im\partial_{\bar w}Q .
\end{gather*}
Hence $\partial_{\bar w}Q=-\frac18|\nabla V|^2(\partial_1\alpha-i\partial_2\alpha)=-\frac14|\nabla V|^2\partial_w\alpha=-(\partial_w\alpha)|V_w|^2$, and $|V_w|^2=|Q|/\alpha$.
\end{proof}

In view of the previous proposition, we can bootstrap and use Bers--Vekua representation for the weighted Hopf differential $Q$. The representation $Q=e^sH$ is the similarity principle of the theory of pseudo-analytic, or generalized analytic, functions \cite{Vek62}; 
 in the form needed here, with coefficients in $L^q$, $q>2$, it goes back to \cite{BN54,Boj57}. The only point to check is that our solution, a priori only in $L^1_\loc$, falls into the classical setting.

\begin{lemma}\label{lem:bootstrap}
Let $\Lambda\in L^q_\loc(\Omega')$, $q>2$, and let $Q\in L^1_\loc(\Omega')$ satisfy $\Lambda Q\in L^1_\loc(\Omega')$ and $\partial_{\bar w}Q=\Lambda Q$ in $\mathcal D'(\Omega')$. Then $Q\in W^{1,q}_\loc(\Omega')\cap C^{0,1-2/q}_\loc(\Omega')$. Moreover, for every disc $D\Subset\Omega'$ there is $s\in W^{1,q}(D)\cap C^{0,1-2/q}(\overline D)$ such that the function $H:=e^{-s}Q$ is holomorphic in $D$.
\end{lemma}

\begin{proof}
Let $D'\Subset\Omega'$ be a disc and let $Tg(w):=-\frac1\pi\int_\C\frac{g(\zeta)}{\zeta-w}\,dA(\zeta)$ be the Cauchy transform, so that $\partial_{\bar w}Tg=g$ in $\mathcal D'$. By Weyl's lemma $Q=h+T(\chi_{D'}\Lambda Q)$ in $D'$, with $h$ holomorphic. Since $\Lambda Q\in L^1$ and the kernel $1/\zeta$ is in $L^s_\loc$ for every $s<2$, Young's inequality gives $Q\in L^s_\loc(D')$ for every $s<2$; in particular $Q\in L^{q'}_\loc$, where $q'=q/(q-1)<2$. Choose a slightly smaller disc $D''$ and $p_0\in(q',2)$, so that $Q\in L^{p_0}(D'')$. Whenever $Q\in L^p$ with $p>q'$, the product $\Lambda Q$ is in $L^t$, where $1/t=1/q+1/p<1$. Local $\bar\partial$ estimates give $Q\in W^{1,t}$ on smaller discs. If $t<2$, Sobolev embedding improves the reciprocal integrability exponent by $1/2-1/q>0$. By using a finite sequence of nested discs and, if necessary, slightly lowering an exponent to avoid $t=2$, we reach $t>2$. Thus $Q$ is locally bounded. Now $\Lambda Q\in L^q_\loc$, and the same estimates give $Q\in W^{1,q}_\loc$. For any $D\Subset\Omega'$, set $s=T(\chi_D\Lambda)$. The Cauchy transform is in $W^{1,q}(D)$ and is H\"older continuous on $\overline D$ by Morrey's embedding. The Sobolev product rule gives $\partial_{\bar w}(e^{-s}Q)=0$ in $D$, and Weyl's lemma implies that $H=e^{-s}Q$ is holomorphic there.
\end{proof}

The following is now a simple corollary of the previous regularity.

\begin{corollary}\label{cor:lip}
Under the standing assumptions:
\begin{enumerate}[label=\textup{(\roman*)}]
\item $Q\in W^{1,q}_\loc\cap C^{0,1-2/q}_\loc(\Omega')$ and $V\in W^{1,\infty}_\loc(\Omega')$, with $|\nabla V|^2=4|Q|/\alpha$ a.e.;
\item each $v_j$ has a continuous representative; $\omega_j:=\{v_j>0\}$ are disjoint open sets, $\{V>0\}=\bigcup_j\omega_j$, $\dv(\alpha\nabla v_j)=0$ in $\omega_j$, and $v_j\in W^{2,q}_\loc(\omega_j)\subset C^{1,1-2/q}_\loc(\omega_j)$;
\item no connected component of $\omega_j$ is compactly contained in $\Omega'$;
\item if $\Omega'$ is connected and $V$ is not constant, $H\not\equiv0$ in every disc, so the zeros of $Q$ are isolated and have finite order $\ord(Q;w_0):=\ord(H;w_0)$, which does not depend on the choice of the disc.
\end{enumerate}
\end{corollary}

\begin{proof}
(i) follows from Proposition~\ref{prop:hopf} and Lemma~\ref{lem:bootstrap}, since $\Lambda Q=-\alpha_w|Q|/\alpha\in L^1_\loc$ by \eqref{eq:H}. 

For (ii): $|\nabla v_j|\le |\nabla V|$ a.e., so each $v_j$ is locally Lipschitz. The sets $\omega_j$ are disjoint, and the continuous representative of $V$ agrees with their pointwise sum: this follows from $V=v_j$ a.e. on $\omega_j$ and from continuity (if $V>0$ on a disc, the a.e. partition by the continuous, locally Lipschitz components cannot change labels there). More explicitly, on a disc where $V\ge c>0$, each $v_j$ takes values either $0$ or at least $c$, by continuity and the a.e. equality. Each is therefore identically zero or positive throughout the disc; the latter occurs for exactly one index. In $\omega_j$ the other components vanish, so both inequalities in \eqref{eq:ineq} give $\dv(\alpha\nabla v_j)=0$ there. Testing the equation with $\varphi/\alpha$ gives $\Delta v_j=-\nabla\log\alpha\cdot\nabla v_j\in L^q_\loc(\omega_j)$ because $\nabla v_j$ is bounded, whence $v_j\in W^{2,q}_\loc(\omega_j)$. 

(iii) is proved as in \cite[Cor.~3.1]{LMNS}, by the maximum principle for the $\alpha$-harmonic function $v_j$.

(iv) If $H\equiv0$ in a disc, then $\nabla V=0$ there; by the identity theorem for the local holomorphic factors on overlapping discs, $Q\equiv0$ throughout the connected domain, hence $\nabla V\equiv0$. Two representations $e^{s_1}H_1=e^{s_2}H_2$ on overlapping discs give $H_1/H_2=e^{s_2-s_1}$, continuous and nonvanishing, so the orders agree.
\end{proof}

\begin{remark}
Corollary~\ref{cor:lip}(i) is the analogue of \cite[Cor.~3.1]{LMNS}. The Lipschitz bound is an output of \eqref{eq:hopf}: no monotonicity formula and no uniform estimate on the approximating systems \cite{SZ15,DT23} is needed.
\end{remark}

\subsection{Automatic stationarity of segregated configurations}
The additional condition \eqref{eq:H} in Definition~\ref{def:stationary} can in fact be recovered from the outer inequalities when the scalar weight belongs to $W^{1,q}_\loc$, $q>2$.

\begin{proposition}\label{prop:automatic}
Let $\sigma$ be as in \eqref{eq:ellipticity}. Every configuration $U\in\cS_\sigma(\Omega)$ is a local minimizer of $E_\sigma$, with its prescribed labels. If, in addition, $\alpha=\sqrt{\det\sigma}\circ f^{-1}\in W^{1,q}_\loc(f(\Omega))$ for some $q>2$, then $U\in\cS^*_\sigma(\Omega)$. 
\end{proposition}

\begin{proof}
First work in the original variables. Fix a ball $B\Subset\Omega$ (write $E_\sigma(\cdot;B)$ for the energy integrated over $B$), and let $(w_j)$ be a segregated competitor equal to $(u_j)$ outside $B$ (a competitor with the same trace on $\partial B$ is extended by $u_j$). Write $\hat u_j=2u_j-U$ and $W=\sum_jw_j$. Choose a nonnegative $\chi\in C^\infty_c(\Omega)$ equal to one on $\overline B$. By segregation,
\[
\int \sigma\nabla\hat u_j\cdot\nabla(\chi u_j)
=\int \sigma\nabla u_j\cdot\nabla(\chi u_j).
\]
The left integral is nonnegative by the second inequality in \eqref{eq:ineq}, and the right is nonpositive by the first; hence both vanish. Testing the second inequality with $\chi w_j$ and subtracting gives
\[
\int_B\sigma\nabla\hat u_j\cdot\nabla(w_j-u_j)\ge0.
\]
The tests are legitimate by nonnegative Sobolev approximation. Put
$P=\sum_j\sigma\nabla\hat u_j\cdot\nabla w_j$ and $e(U)=\sigma\nabla U\cdot\nabla U$. At a.e. point, only the gradient of an active component can be nonzero. Thus $|P|\le\sqrt{e(U)e(W)}$ and $\sum_j\sigma\nabla\hat u_j\cdot\nabla u_j=e(U)$. Summing the inequalities (also for countably many labels, by absolute integrability) yields
\[
E_\sigma(W;B)-E_\sigma(U;B)\ge\int_B(e(W)+e(U)-2P)\ge0 .
\]
Note that the integrand in the last expression equals $\sigma\nabla d\cdot\nabla d$ a.e., where $d=d_{\Sigma}(\mathbf U,\mathbf W)$ is the pointwise distance in the metric space $\Sigma$: on the same active branch $d=|U-W|$, on different branches $d=U+W$. On zero sets the corresponding Sobolev gradients vanish. The distance is a Sobolev function with zero trace on $\partial B$. Consequently equality of energies forces $d=0$: the local minimizer with these component traces is unique.

By construction, we need to prove stationarity in scalar coordinates. Fix a disc $D\Subset\Omega'$ and approximate $\alpha$ on $D$ by smooth uniformly elliptic weights $\alpha_h$ converging uniformly and in $W^{1,q}(D)$ (mollify in a slightly larger disc). Let $\mathbf V_h$ minimize the corresponding weighted energy on $D$ with the component traces of $\mathbf V$. For finitely many labels existence follows by the direct method (for countably many labels the same arguments works with slight modifications, that we omit).

By minimality and uniform convergence of the coefficients, each weak limit minimizes the energy for $\alpha$ and has the prescribed traces. The uniqueness just proved identifies it with $\mathbf V$. The energies converge by testing with $\mathbf V$ and weak lower semicontinuity. The convergence of the energy give $V_h\to V$ strongly in $W^{1,2}(D)$.

The one-sided variations of Lemma~\ref{lem:minimizers} apply also to the countable tuples (they modify one signed branch and truncate the others); the energy and all gradient sums converge absolutely. Inner variations for the smooth weights are admissible and differentiable. Hence $V_h$ is stationary, and $Q_h=\alpha_h(V_h)_w^2=e^{s_h}H_h$ on $D$, where $H_h$ is holomorphic and $s_h=T(\chi_D\Lambda_h)$; this representation follows from the same product rule as in Lemma~\ref{lem:bootstrap} on compact subdiscs. By Proposition~\ref{prop:hopf}, $\|\Lambda_h\|_{L^q(D)}$ is uniformly bounded, and therefore $\|s_h\|_{L^\infty(D)}$ is uniformly bounded. Also $\|Q_h\|_{L^1(D)}=E_{\alpha_h}(V_h;D)/4$ is uniformly bounded. The holomorphic mean-value estimate on a smaller disc $D'\Subset D$ yields
\[
\|Q_h\|_{L^\infty(D')}\le C\|H_h\|_{L^1(D)}
\le C'\|Q_h\|_{L^1(D)}.
\]
Consequently $\nabla V_h$ is uniformly bounded on $D'$, and its strong $L^2$ limit $\nabla V$ is bounded there too. The integrability condition \eqref{eq:H} follows. We can pass to the limit in \eqref{eq:stationarity} on $D'$: the quadratic gradient terms converge strongly in every finite $L^p$ there, by interpolation with the uniform bound, and $\nabla\alpha_h\to\nabla\alpha$ in $L^q$. Since the discs are arbitrary, this proves stationarity.
\end{proof}

\section{Structure of the nodal set}\label{sec:structure}

We keep the standing assumptions of Section~\ref{sec:hopf}, assume $\Omega'$ connected and $V$ not constant. Let $\cN_V=\{V=0\}$.

The local structure of the free boundary near a point $w_0\in\cN_V$ is obtained by a blow-up analysis, which is much simpler than in the real-variable approach because the Hopf differential tells us in advance what the blow-up must be. The order $n$ of vanishing of $Q$ at $w_0$ fixes the homogeneity $(n+2)/2$ of the rescalings, and the rescaled Hopf differentials converge to a monomial $c\,\zeta^n$. At the same time, the rescaled coefficients become constant in the limit. Every blow-up is therefore a stationary configuration for the Dirichlet energy with Hopf differential $c\,\zeta^n$, and by \cite{LMNS} there is only one such configuration: $|\Re(c'\zeta^{(n+2)/2})|$, for $c'$ suitably determined, and its free boundary consists of $n+2$ equally spaced half-lines. 

Two preliminary lemmas are needed to make the compactness argument work and to transfer the information from the blow-up back to $V$. The first one (Lemma~\ref{lem:nondeg}) is a nondegeneracy property: where $|\nabla V|$ is bounded below, a species which is present in a disc must reach a height proportional to the radius. The second one (Lemma~\ref{lem:finite}) uses this to show that the number of species in a disc around $w_0$ is bounded independently of the scale. Together they prevent new species from appearing at small scales, so that the convergence to the blow-up is a convergence of configurations and not only of the rescaled functions $V_r$. 

The final step (Theorem~\ref{thm:main-iso}) uses the blow-up to locate the free boundary in thin tubes around the $n+2$ half-lines, and the implicit function theorem, applied to the difference of the two species present in each tube, to show that each tube contains exactly one $C^{1,\gamma}$ arc.

\subsection{Nondegeneracy and local finiteness}

\begin{lemma}[Nondegeneracy]\label{lem:nondeg}
Let $D_{2r}(p)\Subset\Omega'$ and assume $|Q|\ge\alpha\lambda^2/4$ in $D_{2r}(p)$ for some $\lambda>0$ (i.e.\ $|\nabla V|\ge\lambda$). If $\omega_k\cap D_r(p)\neq\emptyset$, then $\sup_{D_{2r}(p)}v_k\ge\lambda r$.
\end{lemma}

\begin{proof}
Let $a\in\omega_k\cap D_r(p)$ and let $\gamma$ be a maximal solution of $\gamma'=\nabla v_k(\gamma)/|\nabla v_k(\gamma)|$, $\gamma(0)=a$, in $\omega_k\cap D_{2r}(p)$ (the field is continuous by Corollary~\ref{cor:lip}(ii) and $|\nabla v_k|=|\nabla V|\ge\lambda$ there). Along $\gamma$, $\frac{d}{dt}v_k(\gamma(t))=|\nabla v_k(\gamma(t))|\ge\lambda$, so $\gamma$ cannot approach $\partial\omega_k$. Since $v_k$ is bounded on $D_{2r}(p)$, $\gamma$ cannot be defined for all $t\ge0$ inside $D_{2r}(p)$; being of unit speed, it then has a limit point which must lie on $\partial D_{2r}(p)$. Hence its length is at least $r$ and $v_k(\gamma(t))\ge\lambda r$ for some $t$.
\end{proof}

\begin{lemma}[Local finiteness]\label{lem:finite}
Every compact set $E\subset\Omega'$ meets only finitely many $\omega_j$. More precisely, if $w_0\in\Omega'$ and $n=\ord(Q;w_0)$, there is $r_0>0$ such that for every $r<r_0$ and every $R\ge1$ with $Rr<r_0$, the disc $D_{Rr}(w_0)$ meets at most $N_0(R)$ components $\omega_j$, where $N_0(R)$ does not depend on $r$.
\end{lemma}

\begin{proof}
Choose $r_0$ so that on $D_{4r_0}(w_0)$ the two-sided estimate
$c_1|w-w_0|^n\le |Q(w)|\le c_2|w-w_0|^n$ holds, and this disc is compactly contained in $\Omega'$. Put $s=Rr<r_0$. Every connected component of a positivity set meeting $D_s(w_0)$ also meets the circle of radius $2s$ about $w_0$, since otherwise its closure would be compactly contained in $\Omega'$ in contradiction to Corollary~\ref{cor:lip}(iii). At a point of that circle in the component, apply the gradient-curve proof of Lemma~\ref{lem:nondeg} on a disc of radius $s/4$ (the curve remains in the same component). On these discs $|\nabla V|\ge c s^{n/2}$ and on $D_{3s}(w_0)$ the Lipschitz constant is at most $C s^{n/2}$. Each component therefore contains a disc of radius $c' s$ in $D_{3s}(w_0)$; these discs are pairwise disjoint. An area comparison bounds even the number of connected components, independently of $s$. Covering a compact set by finitely many such neighbourhoods proves the first assertion.
\end{proof}

\subsection{Blow-up}

Fix $w_0\in\cN_V$, $n=\ord(Q;w_0)\ge0$, and write $H(w)=(w-w_0)^nk(w)$ with $k(w_0)\neq0$ near $w_0$. For $r>0$ small we set
\[
V_r(\zeta)=r^{-\frac{n+2}{2}}\,V(w_0+r\zeta),\qquad \alpha_r(\zeta)=\alpha(w_0+r\zeta),\qquad Q_r(\zeta)=r^{-n}Q(w_0+r\zeta).
\]
Then $V_r\in\cS^*_{\alpha_r I}$ in $D_{r_0/r}$, $(\partial_\zeta V_r(\zeta))^2=Q_r(\zeta)/\alpha_r(\zeta)$, and
\begin{equation}\label{eq:Gr}
Q_r(\zeta)\to c'\alpha(w_0)\,\zeta^n\quad\text{locally uniformly},\qquad c':=\frac{e^{s(w_0)}k(w_0)}{\alpha(w_0)}\neq0,
\end{equation}
\begin{equation}\label{eq:alphar}
\alpha_r\to\alpha(w_0)\ \text{locally uniformly},\qquad \|\nabla\alpha_r\|_{L^q(D_R)}=r^{1-2/q}\|\nabla\alpha\|_{L^q(D_{Rr}(w_0))}\to0 .
\end{equation}

\begin{proposition}[Characterization of the blow-up]\label{prop:blowup}
As $r\to0$, $V_r\to V_0$ locally uniformly and in $W^{1,2}_\loc(\C)$, where
\begin{equation}\label{eq:V0}
V_0(\zeta)=\big|\Re F_0(\zeta)\big|,\qquad F_0(\zeta)=\frac{4\sqrt{c'}}{n+2}\,\zeta^{\frac{n+2}{2}} ,
\end{equation}
with either choice of the square root (the absolute value makes the expression independent of the branch). In particular $V_0$ is positive outside $n+2$ half-lines from the origin, equally spaced by the angle $2\pi/(n+2)$.
\end{proposition}

\begin{proof}
By \eqref{eq:Gr}, $|\nabla V_r|^2=4|Q_r|/\alpha_r$ is bounded on compact sets uniformly in $r$, and $V_r(0)=0$. By Ascoli--Arzelà, every sequence $r_m\to0$ has a subsequence along which $V_r\to V_0$ locally uniformly and $\nabla V_r\to\nabla V_0$ weakly$^*$. By Lemma~\ref{lem:finite}, on each $D_R$ only $N_0(R)$ species are present; the actual labels can be kept fixed by local finiteness on a fixed neighbourhood of $w_0$; after a further subsequence each component converges, $v_{j,r}\to v_{j,0}$, and $V_0=\sum_jv_{j,0}$ with $v_{j,0}v_{k,0}=0$. The inequalities \eqref{eq:ineq} pass to the limit with $\alpha_r\to\alpha(w_0)$, so $V_0\in\cS_{I}(D_R)$ after discarding the trivial components.

Let $\mu_r=\dv(\alpha_r\nabla V_r)$. This is a nonnegative Radon measure (sum of \eqref{eq:ineq}) supported in $\{V_r=0\}$ by Corollary~\ref{cor:lip}(ii). For $\varphi\in C^\infty_c$, testing with the Lipschitz function $V_r\varphi$ (by approximation), we get $\int\alpha_r\nabla V_r\cdot\nabla(V_r\varphi)=-\int V_r\varphi\,d\mu_r=0$, that is
\[
\int\alpha_r|\nabla V_r|^2\varphi=-\int\alpha_rV_r\nabla V_r\cdot\nabla\varphi\ \longrightarrow\ -\alpha(w_0)\int V_0\nabla V_0\cdot\nabla\varphi .
\]
The limit measure $\mu_0=\alpha(w_0)\Delta V_0\ge0$ vanishes on the open set $\{V_0>0\}$, since there $V_r>0$ eventually on compact sets. Hence the same computation gives $\alpha(w_0)\int|\nabla V_0|^2\varphi=-\alpha(w_0)\int V_0\nabla V_0\cdot\nabla\varphi$. Therefore $\int|\nabla V_r|^2\varphi\to\int|\nabla V_0|^2\varphi$, which together with weak convergence gives $\nabla V_r\to\nabla V_0$ in $L^2_\loc$.

By the strong convergence of the gradients, $(\partial_\zeta V_r)^2\to(\partial_\zeta V_0)^2$ in $L^1_\loc$, hence by \eqref{eq:Gr}
\[
(\partial_\zeta V_0)^2=c'\zeta^n\quad\text{a.e.}
\]
In \eqref{eq:stationarity} for $(V_r,\alpha_r)$, the quadratic terms converge by the strong convergence of the gradients and  by \eqref{eq:alphar}
$$\big|\int(X\cdot\nabla\alpha_r)|\nabla V_r|^2\big|\le C\|X\|_\infty\|\nabla\alpha_r\|_{L^q(\operatorname{supp}X)}\to0.$$
Hence $V_0$ is stationary for the Dirichlet energy, i.e.\ $V_0\in\cU(D_R)$ in the sense of \cite{LMNS}, for every $R$.

Since $0\in\{V_0=0\}$, \cite[Prop.~3.5]{LMNS} (applied in $D_R$, by scaling) gives $V_0=|\Re F_{0,f}|$ with $f=c'\zeta^n$ and $F_{0,f}(\zeta)=2\int_0^\zeta(c't^n)^{1/2}dt$, which is \eqref{eq:V0}. The limit does not depend on the subsequence, so the whole family converges.
\end{proof}

\subsection[Proof of Theorem 1]{\texorpdfstring{Proof of Theorem~\ref{thm:main-iso}}{Proof of Theorem 1}}

We can now prove Theorem~\ref{thm:main-iso}, stated in the Introduction: in isothermal coordinates the free boundary has the same qualitative structure as the one for the segregation governed by the Laplacian. Here $\alpha$ satisfies \eqref{eq:alpha-hyp}, $\Omega^\prime$ is connected and $V\in\cS_{\alpha I}(\Omega^\prime)$ is nonconstant.

\begin{proof}[Proof of Theorem~\ref{thm:main-iso}]
By Proposition~\ref{prop:automatic} the configuration is stationary, so (i) is Corollary~\ref{cor:lip}, and (v) follows from Proposition~\ref{prop:blowup}. Let $n=\ord(Q;w_0)$ and denote the $n+2$ distinct nodal directions of $V_0$ by $\theta_i$. We show that on every sufficiently small annulus around $w_0$ there is exactly one nodal graph in each of these directions.

Fix a small angular aperture $\delta>0$ so that the wedges about the $\theta_i$ of aperture $4\delta$ are disjoint. In rescaled coordinates use the large annulus $1/4<|\zeta|<4$ and the smaller annulus $1/2\le |\zeta|\le2$. Outside the wedges of aperture $\delta$ in the smaller annulus, $V_0$ has a positive minimum and hence $V_r>0$ for all sufficiently small $r$. Fix a direction $\theta_i$. Within the large annulus choose a wedge $C_i$ with $|\arg\zeta-\theta_i|<2\delta$, and inside it the compact wedge
$C'_i=\{1/2\le|\zeta|\le2,\ |\arg\zeta-\theta_i|\le\delta\}$.
The two sides of the ray in $C_i$ are connected subsets of $\{V_0>0\}$. On every compact connected subset of either side, $V_r>0$ eventually, so it has just one label. Along any sequence $r_h\downarrow0$, pass to a subsequence so that the component limits exist with fixed labels, by Lemma~\ref{lem:finite}; each of the two sides of $C_i$ then has a single label in the limit, say $j$ and $\ell$.

There cannot be another label in $C'_i$ along this subsequence. Indeed, if some $v_{k,r_h}>0$ there with $k\notin\{j,\ell\}$, a ball of fixed radius about such a point lies in $C_i$, where $|\nabla V_{r_h}|$ is uniformly bounded below. Lemma~\ref{lem:nondeg} would give $\sup v_{k,r_h}\ge c>0$ on a compact enlargement of $C'_i$ in $C_i$. Passing to the limit contradicts the fact that the two sides have labels $j,\ell$ and $V_0=0$ on their common ray. The same argument applies on slightly larger compact wedges than $C'_i$. Moreover $j\ne\ell$: otherwise in such a wedge only one label is present, and both inequalities imply that $V_{r_h}$ is $\alpha_{r_h}$-harmonic. The limit $V_0=|\Re F_0|$ would be harmonic across the ray, whereas its normal derivative has a nonzero jump there.

It follows that the signed differences $b_h=v_{\ell,r_h}-v_{j,r_h}$ are $\alpha_{r_h}$-harmonic on a neighbourhood of $C'_i$. They are uniformly Lipschitz and, after choosing the sign, converge uniformly to the local branch $\Re F_0$ which changes sign across the ray. Since
$\Delta b_h=-\nabla\log\alpha_{r_h}\cdot\nabla b_h$ and the right-hand side is bounded in $L^q$, the interior $W^{2,q}$ estimate gives convergence in $C^1$ on $C'_i$ (up to subsequences). For $\delta$ sufficiently small, the angular derivative of this branch is bounded away from zero throughout $C'_i$, and its values on the two angular edges have opposite signs. Thus, for each radius in $[1/2,2]$, the zero set of $b_h$ has exactly one point in $C'_i$. The implicit function theorem gives a $C^{1,1-2/q}$ polar graph, with tangents converging uniformly to the ray as $h\to\infty$. The argument applies to every sequence of scales, and therefore these properties hold for all sufficiently small scales. Taking $\delta$ arbitrarily small also proves convergence of the tangents.

The graphs on overlapping annuli agree by uniqueness of the zero at each radius. Returning to the original scale gives exactly $n+2$ arcs ending at $w_0$, with equally spaced limiting tangents. Each arc is $C^1$ up to $w_0$: its polar graph has a continuous limiting tangent, and the radial parametrization has derivative tending to the unit vector in the limiting direction. In particular the punctured neighbourhood has precisely $n+2$ nodal sectors. This proves (ii) and (iv) for $n\ge1$, with isolatedness following from Corollary~\ref{cor:lip}(iv).

If $n=0$, the same argument gives two arcs and precisely two connected positivity sectors in a disc, with distinct labels. No other species is present there, so their difference $b=v_\ell-v_j$ is $\alpha$-harmonic throughout the disc, including its centre, by the two outer inequalities. Thus $b\in W^{2,q}$, and $|\nabla b(w_0)|^2=4|Q(w_0)|/\alpha(w_0)>0$ by continuity. The implicit function theorem gives the entire $C^{1,1-2/q}$ arc and the one-sided gradient identity in (iii).
\end{proof}

\subsection{Consequences of Theorem~\ref{thm:main-iso}}

Here we give three corollaries of the main theorem.
\begin{maincor}[$\det\sigma$ constant, $\sigma$ measurable]\label{thm:A}
	Assume \eqref{eq:ellipticity} and $\det\sigma\equiv\mathrm{const}$ a.e. Let $\rho\colon f(\Omega)\to\D$ be a Riemann map and $\Psi:=\rho\circ f$. Then $U\in\cS_\sigma(\Omega)$ if and only if $U\circ\Psi^{-1}$ is a stationary segregated configuration for the Dirichlet energy in $\D$ (for finitely many nontrivial components, as in \cite{LMNS}). In particular, for every nonconstant $U\in\cS_\sigma(\Omega)$, $U\in C^{0,1/K}_\loc(\Omega)$; near every point $x_0\in\cN_U$, $U=|\Re(F\circ\Psi)|$, where $F$ is the local primitive of $2(f_V)^{1/2}$ normalized to vanish at $\Psi(x_0)$ (the modulus of its real part is independent of the branch), and $f_V$ is the holomorphic Hopf differential of $V=U\circ\Psi^{-1}$; $m_U(x_0)=2+\ord_U(x_0)$; and among configurations with a finite number of at least two nontrivial species, those having no junctions of multiplicity greater than three are generic, in the energy space $L^{1,2}(\Omega)$ (Proposition~\ref{prop:generic}).
\end{maincor}

\begin{proof}
If $\det\sigma\equiv c$, then $\alpha\equiv\sqrt c$ and \eqref{eq:hopf} says that $Q$ is holomorphic: $V\in\cS^*_{I}(f(\Omega))$ is exactly a stationary segregated configuration for the Dirichlet energy, and so is $V\circ\rho^{-1}$ on $\D$, since both the inequalities \eqref{eq:ineq} and \eqref{eq:stationarity} are conformally invariant when $\alpha$ is constant. Conversely, every $W\in\cU(\D)$ gives $W\circ\Psi\in\cS^*_\sigma(\Omega)$ by Lemma~\ref{lem:reduction} and Definition~\ref{def:stationary}. The local representation is given by \cite[Props.~3.5 and~4.1]{LMNS}, applied on discs $D_r$, $r<1$, where only finitely many species are present (Lemma~\ref{lem:finite}), rescaled to $\D$ and transported by the homeomorphism $\Psi^{-1}$ (Hölder continuity as in the proof of Corollary~\ref{thm:C}). The genericity statement is Proposition~\ref{prop:generic} below.
\end{proof}

We now state precisely the genericity in Corollary~\ref{thm:A}. We denote by $L^{1,2}(\Omega)$ the space of functions $u\in W^{1,2}_\loc(\Omega)$ with $\nabla u\in L^2(\Omega)$, normed by
\[
\|u\|_{L^{1,2}(\Omega)}:=\|\nabla u\|_{L^2(\Omega)}+\|u\|_{L^2(B)},
\]
where $B\Subset\Omega$ is a fixed disc. This is the classical space of Beppo Levi type, or Dirichlet space, of Deny and Lions \cite{DL54}.
Since $\Omega$ is connected, different choices of $B$ give equivalent norms, by the Poincaré inequality on chains of discs; if $\Omega$ is a bounded Lipschitz domain, then $L^{1,2}(\Omega)=H^1(\Omega)$ with equivalent norms.

\begin{proposition}[Genericity of triple junctions]\label{prop:generic}
	Assume \eqref{eq:ellipticity} and $\det\sigma\equiv\mathrm{const}$ a.e., and let $\Psi$ be as in Corollary~\ref{thm:A}. Let $\cU_\sigma(\Omega)$ be the set of $U\in\cS^*_\sigma(\Omega)\cap L^{1,2}(\Omega)$ with a finite number $N\ge2$ of nontrivial components. Then $U\mapsto U\circ\Psi^{-1}$ is a bijection from $\cU_\sigma(\Omega)$ onto the class $\cU(\D)$ of stationary segregated configurations for the Dirichlet energy in $\D$ with $N\ge2$ nontrivial components considered in \cite{LMNS}, and it is the restriction of a linear homeomorphism of $L^{1,2}(\Omega)$ onto $H^1(\D)$; the configurations in $\cU_\sigma(\Omega)$ having only triple junctions form a residual subset of the closure of $\cU_\sigma(\Omega)$ in $L^{1,2}(\Omega)$.
\end{proposition}

\begin{proof}
Let $C_\Psi W:=W\circ\Psi$. By Lemma~\ref{lem:reduction} and the conformal invariance of the Dirichlet integral, $\int_\Omega\sigma\nabla(C_\Psi W)\cdot\nabla(C_\Psi W)\,\d x=\sqrt c\int_\D|\nabla W|^2\d y$, so by \eqref{eq:ellipticity}
\[
K^{-2}\|\nabla W\|_{L^2(\D)}^2\le\|\nabla(C_\Psi W)\|_{L^2(\Omega)}^2\le K^{2}\|\nabla W\|_{L^2(\D)}^2 .
\]
For the $L^2$ part, let $B'=\Psi(B)\Subset\D$. Since $\Psi^{-1}$ is $K$-quasiconformal, $J_{\Psi^{-1}}\in L^p(B')$ for some $p>1$ \cite{Geh73}, hence
\[
\int_B|C_\Psi W|^2\d x=\int_{B'}|W|^2J_{\Psi^{-1}}\,\d y\le\|W\|_{L^{2p'}(B')}^2\,\|J_{\Psi^{-1}}\|_{L^p(B')}\le C\|W\|_{H^1(\D)}^2
\]
by the Sobolev embedding; the symmetric estimate, with the roles of $\Psi$ and $\Psi^{-1}$ exchanged, uses the local Sobolev embedding in $\Omega$ and the fact that different discs $B$ give equivalent norms on $L^{1,2}(\Omega)$. Since $\|\nabla W\|_{L^2(\D)}+\|W\|_{L^2(B')}$ is an equivalent norm on $H^1(\D)$, $C_\Psi$ is a linear homeomorphism of $H^1(\D)$ onto $L^{1,2}(\Omega)$. By the first part of the proof it maps $\cU(\D)$ onto $\cU_\sigma(\Omega)$, preserving the number of components, hence it maps the $H^1(\D)$-closure of $\cU(\D)$ onto the $L^{1,2}(\Omega)$-closure of $\cU_\sigma(\Omega)$; since multiplicities are topological, it maps configurations with only triple junctions onto configurations with only triple junctions. Residual sets are preserved by homeomorphisms, and the proposition follows from \cite[Thm.~1.1]{LMNS}.
Note that Proposition~\ref{prop:generic} is a statement about the topology of $L^{1,2}(\Omega)$. It does not imply genericity with respect to the coarser topology of $H^1_\loc(\Omega)$: the open dense sets provided by \cite{LMNS} need not be open in that topology, since convergence in $H^1_\loc(\Omega)$ allows energy to concentrate near $\partial\Omega$.
\end{proof}

\begin{remark}
In Proposition~\ref{prop:generic} the space $L^{1,2}$, rather than $H^1(\Omega)$, is the natural one: the change of variables $\Psi$ transforms $E_\sigma$ into the Dirichlet energy, and hence preserves the norm of the gradient up to constants depending on $K$, but it does not preserve $L^2$ norms, because its Jacobian is not bounded. 
In fact, composition with a homeomorphism of planar domains is an isomorphism of the spaces $L^{1,2}$ if and only if the homeomorphism is quasiconformal \cite{VG75}.
\end{remark}

The second corollary concerns the regular scenario.

\begin{maincor}[$\sigma$ Lipschitz]\label{thm:B}
Assume \eqref{eq:ellipticity} and $\sigma\in W^{1,\infty}_\loc(\Omega)$. Let $U\in\cS_\sigma(\Omega)$, $U\not\equiv\mathrm{const}$. Then $U$ is locally Lipschitz, and the nodal set splits as $\cN_U=\mathcal R_U\cup\mathcal C_U$, where $\mathcal R_U=\{m_U=2\}$ is a locally finite union of $C^{1,\gamma}$ arcs for every $\gamma<1$, and $\mathcal C_U=\{m_U\ge3\}$ is discrete. For $x_0\in\cN_U$, $m:=m_U(x_0)=2+\ord_U(x_0)$; exactly $m$ arcs of $\mathcal R_U$ end at $x_0\in\mathcal C_U$, they are $C^1$ up to $x_0$, and consecutive tangent directions form equal angles $2\pi/m$ \emph{with respect to the scalar product $\sigma(x_0)^{-1}\xi\cdot\eta$}. Finally, for every $x_0\in \mathcal C_U$ there are $c>0$ and $\theta_0\in\R$ such that
\begin{equation}\label{eq:expansion}
U(x)=c\,\Big|\Re\Big(e^{i\theta_0}\big(A(x-x_0)\big)^{m/2}\Big)\Big|+o\big(|x-x_0|^{m/2}\big),\qquad A:=Df(x_0),
\end{equation}
where $A(x-x_0)$ is read as a complex number.
\end{maincor}

\begin{proof}
By Lemma~\ref{lem:reg-f}, $f$ is a $C^{1,\gamma}$ diffeomorphism and $\alpha$ is Lipschitz, so \eqref{eq:alpha-hyp} holds with every $q<\infty$ and \eqref{eq:H} is automatic. By Lemma~\ref{lem:reduction}, Theorem~\ref{thm:main-iso} applies to $V=U\circ f^{-1}$, and all statements are transported by $f^{-1}$. Arcs remain $C^{1,\gamma}$, $\sigma$-harmonicity is preserved (Lemma~\ref{lem:reduction}) and multiplicities are topological. For the angles: tangent directions at $x_0$ are mapped by $A=Df(x_0)$, and by \eqref{eq:f}
\[
A\xi\cdot A\eta=J_f(x_0)\,G_\sigma(x_0)\xi\cdot\eta=J_f(x_0)\sqrt{\det\sigma(x_0)}\,\sigma(x_0)^{-1}\xi\cdot\eta,
\]
so Euclidean angles in the $w$-plane are angles for the scalar product $\sigma(x_0)^{-1}\xi\cdot\eta$ in the $x$-plane. For \eqref{eq:expansion}: write $f(x)-f(x_0)=A(x-x_0)+O(|x-x_0|^{1+\gamma})$, and use Theorem~\ref{thm:main-iso}(v) together with $\Lip(V;D_\rho(w_0))=O(\rho^{n/2})$, which follows from $|Q(w)|=O(|w-w_0|^n)$:
\[
\big|V(f(x))-V\big(w_0+A(x-x_0)\big)\big|=O\big(|x-x_0|^{\frac n2}\big)\,O\big(|x-x_0|^{1+\gamma}\big)=o\big(|x-x_0|^{\frac{n+2}{2}}\big).
\]
\end{proof}

The next corollary shows that only the regularity of $\det\sigma$ matters: the anisotropic part of $\sigma$ may remain merely measurable. The same phenomenon appears in \cite{AN01,AN03} for $\sigma$-harmonic mappings: after a quasiconformal change of variables the coefficient becomes $\mathrm{diag}\,(1,\det\sigma\circ f^{-1})$ \cite[(34)--(36)]{AN01}, and the Hölder continuity of $\det\sigma$ alone ensures that univalent $\sigma$-harmonic mappings are locally quasiconformal \cite[Thm.~2.2]{AN03}.

\begin{maincor}[$\sigma$ measurable, $\det\sigma$ regular]\label{thm:C}
Assume \eqref{eq:ellipticity} and that $\sqrt{\det\sigma}\in W^{1,p}_\loc(\Omega)$ for some $p>2$. 
Let $U\in\cS_\sigma(\Omega)$, $U\not\equiv\mathrm{const}$. Then $U\in C^{0,1/K}_\loc(\Omega)$, $V=U\circ f^{-1}$ is locally Lipschitz, $m_U(x_0)=2+\ord_U(x_0)$ for every $x_0\in\cN_U$, and the points of multiplicity $\ge3$ are isolated. Moreover every $x_0\in\cN_U$ has a neighbourhood in which $\cN_U$ consists of $m=m_U(x_0)$ arcs ending at $x_0$, whose images under $f$ are $C^1$ up to $f(x_0)$, with consecutive tangent directions forming equal angles $2\pi/m$, and there are $c>0$ and $\theta_0\in\R$ such that
\[
U(x)=c\,\Big|\Re\Big(e^{i\theta_0}\big(f(x)-f(x_0)\big)^{m/2}\Big)\Big|+o\big(|f(x)-f(x_0)|^{m/2}\big).
\]
\end{maincor}

\begin{proof}
By Lemma~\ref{lem:composition}, \eqref{eq:alpha-hyp} holds for some $q>2$, and Proposition~\ref{prop:automatic} gives stationarity. Theorem~\ref{thm:main-iso} applies to $V$, and topological statements are transported by the homeomorphism $f^{-1}$. Since $f$ is $K$-quasiconformal it is locally $1/K$-Hölder, hence $U=V\circ f\in C^{0,1/K}_\loc$.
\end{proof}

\begin{remark}
The hypothesis in Corollary~\ref{thm:C} holds in particular if $\det\sigma$ is locally Lipschitz.
\end{remark}

We conclude by establishing an index formula in the same vein as in \cite{LMNS}.

\begin{corollary}[Index formula]\label{cor:index}
Let the assumptions of Corollary~\ref{thm:A}, \ref{thm:B} or~\ref{thm:C} hold, with $U$ nonconstant. Assume $\partial\Omega$ is a Jordan curve, that $U=\sum_{j=1}^Nu_j$ with $N<\infty$ and each $\omega_j=\{u_j>0\}$ connected, that $U$ extends continuously to $\overline\Omega$ and vanishes at only finitely many points of $\partial\Omega$, and that $\mathcal C_U=\{x\in\cN_U:m_U(x)\ge3\}$ is finite. Put $B_U=\partial\Omega\cap\overline{\cN_U}$. Then
\begin{equation}\label{eq:index}
\sum_{x\in\mathcal C_U}(m_U(x)-2)+\sum_{x\in B_U}(m_U(x)-2)=N-T-1,
\end{equation}
where $T$ is the number of connected components of $\overline{\cN_U}$ and, at a boundary vertex $x\in B_U$, $m_U(x)$ is the number of incident nodal arcs plus one (the number of local positivity sectors in a topological neighbourhood inside the Jordan domain). In particular, if exactly one nodal arc ends at each point of $B_U$, then $\sum_{x\in\mathcal C_U}(m_U(x)-2)=N-T-1$.
\end{corollary}
\begin{proof}
The conclusion is immediate if the nodal set is empty. Otherwise every end of a regular arc either terminates at a point of $\mathcal C_U$ or approaches the boundary. In the latter case its limit set is connected and contained in the finite set of boundary zeros, so it has a single endpoint. There are finitely many arcs incident to interior singular points, by the local structure theorem and finiteness of $\mathcal C_U$. Every remaining arc is a crosscut of the Jordan domain: a loop whose two ends coincide, or a closed interior arc, would enclose a domain on whose boundary $U=0$, contradicting the maximum principle in any positive component there. Distinct crosscuts are disjoint except possibly at boundary endpoints. Removing any finite collection of $k$ such crosscuts from a Jordan domain gives at least $k+1$ regions, each containing a point with $U>0$ since $\cN_U$ has empty interior. Since the number of positivity components is $N$, there are only finitely many crosscuts.

Thus $\overline{\cN_U}$ is a finite embedded graph with interior vertices $\mathcal C_U$ and boundary vertices $B_U$. It is a forest: any cycle would be a Jordan curve on which $U=0$, enclosing a positive component with zero boundary values, again impossible. Each component meets the boundary, since otherwise a finite tree with all vertex degrees at least two would contain a cycle. Put $I=\#\mathcal C_U$ and $M=\#B_U$. The number of nodal edges is $I+M-T$. Adjoining the $M$ boundary edges gives a connected planar graph with $I+M$ vertices, $I+2M-T$ edges and $N+1$ faces. Euler's formula gives $M=N+T-1$. The sum of vertex degrees minus two in this augmented graph is $2N-2$. An interior vertex has degree $m_U(x)$, and a boundary vertex has degree $m_U(x)+1$; subtracting $M$ gives exactly \eqref{eq:index}. Boundary zeros not reached by nodal arcs are not vertices of the nodal forest and must not be included in the sum.
\end{proof}

\begin{remark}
The restriction to $B_U$ in \eqref{eq:index} is essential. On the unit disc take $u(z)=\Re(z-z^2)$ and $U=|u|$ with components $u^+$ and $u^-$. The boundary zero at $z=1$ is not the endpoint of a nodal arc: $u(x+iy)=x(1-x)+y^2>0$ in the disc near that point. Including this zero as a vertex in the sum would add the spurious contribution $1-2=-1$.
\end{remark}

\section[A class of counterexamples when alpha is discontinuous]{\texorpdfstring{A class of counterexamples when $\alpha$ is discontinuous}{A class of counterexamples when alpha is discontinuous}}\label{sec:sharpness}

We start recalling the checkerboard of Meyers \cite{Mey63}, in the form used in \cite{AN03}: for $K>1$,
\begin{equation}\label{eq:checker}
	\sigma(x)=a(x)I,\qquad a(x)=\begin{cases}K^{-1}&x_1x_2>0,\\ K&x_1x_2<0.\end{cases}
\end{equation}
It is extremal for the Hölder exponent of $\sigma$-harmonic functions, and in its periodic version its effective conductivity is the identity; see \cite[Rem.~3.1]{AN03}. Here $\sigma/\sqrt{\det\sigma}=I$, so $f=\mathrm{id}$, $\alpha=a$ and $Q=a\,u_z^2$: the obstruction comes entirely from the jump of $\det\sigma$.

In this section we prove the following proposition. 

\begin{proposition}[A class of counterexamples]\label{thm:D}
Let $\sigma$ be the checkerboard.
Then there exists a family of explicit solutions $u_n$ of $\dv(\sigma \nabla u_n)=0$, $n\in\Nz$, homogeneous of degree $\mu_n=\frac4\pi\arctan K+4n$, 
such that $U=|u_n|$ is a segregated configuration and, although the multiplicity formula \eqref{eq:index-two} still holds at the origin, with $m_U(0)=8n+2$, one has $|Q(x)|\asymp|x|^{2\mu_n-2}$ near the origin. If $\frac8\pi\arctan K\notin\N$, the radial decay exponent is not an integer and $Q$ admits no representation \eqref{eq:GeH}: the integer-order representation in Theorem~\ref{thm:main-iso}(i) fails, and its multiplicity formula cannot be extended using the radial decay exponent.
\end{proposition}

\begin{proof}
Let $\mu=\mu_n:=\frac4\pi\arctan K+4n$, $n\in\Nz$, so that $\tan(\mu\pi/4)=K$. In polar coordinates let
\[
u(r,\theta)=r^\mu w(\theta),\qquad w(\theta)=\begin{cases}\sin\big(\mu(\tfrac\pi4+\theta)\big),&-\tfrac\pi4\le\theta\le0,\\ K\cos\big(\mu(\tfrac\pi4-\theta)\big),&0\le\theta\le\tfrac\pi4,\end{cases}
\]
extended to $\R^2$ by even reflection across the line $\theta=\pi/4$ and odd reflection across the line $\theta=-\pi/4$. It is easy to verify that $\dv(\sigma\nabla u)=0$ in $\R^2$ (on $\theta=0$ the continuity of $u$ and of $a\,\partial_\theta u$ both reduce to $\tan(\mu\pi/4)=K$), that $u$ changes sign across exactly $8n+2$ rays, and that $|\nabla u|^2=r^{2\mu-2}(\mu^2w^2+w'^2)$, where $w$ and $w'$ do not vanish together. The two species $u^\pm=\max\{\pm u,0\}$ satisfy \eqref{eq:ineq}: $\dv(\sigma\nabla u^\pm)\ge0$ by Kato's inequality, and $u^\pm-u^\mp=\pm u$ is $\sigma$-harmonic. Hence $U=|u|\in\cS_\sigma(\R^2)$, Lemma~\ref{lem:geometric}(ii) gives $I(0,u)=4n$, $m_U(0)=8n+2$, and $|Q|=\frac14a|\nabla u|^2\asymp r^{2\mu-2}$. If $Q=e^sH$ with $s$ continuous, then $|Q(x)|\asymp|x|^{\ord(H;0)}$, with an integer exponent; since $2\mu-2\notin\N$ when $\frac8\pi\arctan K\notin\N$, this proves the proposition.
\end{proof}

\begin{remark}[$2k$ sectors]\label{rem:sectors}
Let $k\ge2$ and let $a$ take alternately the values $K^{-1}$ and $K$ on the $2k$ sectors of angle $\pi/k$, with $a=K^{-1}$ on $(0,\frac\pi k)$, a particular case of \cite[Ex.~3.2]{AN03}. For this conductivity there are configurations with $k$ species meeting at the origin at equal angles $2\pi/k$, as in Theorem~\ref{thm:main-iso}(iv), for which the radial decay exponent of $|Q|$ at the origin exceeds $m_U(0)-2$ by $\frac{4k}\pi\big(\arctan K-\frac\pi4\big)$, an arbitrarily large amount. For $k=3$ this is a triple junction with angles $2\pi/3$, at a point where $\det\sigma$ jumps. The computations are elementary and are omitted.
\end{remark}

\begin{remark}[Failure of Lipschitz regularity]
Interchanging $K$ and $K^{-1}$ in the construction for $n=0$ and then rotating the checkerboard by $\pi/2$ gives, for the same conductivity, a weak solution with homogeneity $\mu_-=\frac4\pi\arctan(K^{-1})\in(0,1)$. Its absolute value is a segregated minimizer with two labels (with its own trace on any disc) by Proposition~\ref{prop:automatic}, and is not locally Lipschitz at the origin. In contrast, the family in Proposition~\ref{thm:D} has homogeneity greater than one and does not disprove Lipschitz regularity.
\end{remark}
\begin{remark}[Two further phenomena]\label{rem:checker-geometric}
(a) For $n=0$ the nodal set is a line, $I(0,u)=0$ and $m_U(0)=2$, while $|Q|\asymp r^{2\mu_0-2}\to0$: $Q$ tends to zero at a point which is not a multiple point, which is impossible for regular $\sigma$ (Theorem~\ref{thm:main-iso}(iii)). (b) For $n=1$ the ten nodal rays form the angles $\pi/\mu_1$ (six times) and $\frac\pi2-\frac{3\pi}{2\mu_1}$ (four times), which coincide only for $K=1$.
\end{remark}

\appendix

\section{Minimizers: uniqueness and approximation by competing systems}\label{app:gamma}

In this appendix we justify the motivation given in the Introduction: for every measurable $\sigma$ satisfying \eqref{eq:ellipticity}, minimizers of the segregation problem with prescribed boundary data are unique, and they are the limits of minimizers of the variational competing systems \eqref{eq:system} as $\beta\to+\infty$. No regularity of $\sigma$ is needed, and no uniform estimate on the competing systems is used. Both facts rest on simple variational arguments: the first one on the convexity of the energy along geodesic interpolations in the star $\Sigma_N$, the second one on $\Gamma$-convergence.

Throughout this appendix $\Omega\subset\R^2$ is a bounded connected open set with Lipschitz boundary, $\sigma$ is symmetric, measurable and satisfies \eqref{eq:ellipticity}, and $g=(g_1,\dots,g_N)\in H^{1/2}(\partial\Omega)^N$ is an admissible boundary datum: $g_j\ge0$ and $g_jg_k=0$ a.e.\ on $\partial\Omega$ for $j\ne k$. We set
\begin{align*}
\mathcal A_g&:=\big\{U=(u_1,\dots,u_N)\in W^{1,2}(\Omega)^N:\ u_j\ge0,\ u_j=g_j\text{ on }\partial\Omega\big\},\\
\mathcal A_g^{\rm seg}&:=\big\{U\in\mathcal A_g:\ u_ju_k=0\text{ a.e.\ for }j\ne k\big\},
\end{align*}
and, for $U\in\mathcal A_g$, $e_\sigma(U):=\sum_j\sigma\nabla u_j\cdot\nabla u_j$ and $D_\sigma(U):=\int_\Omega e_\sigma(U)\,\d x$. On $\mathcal A_g^{\rm seg}$, $D_\sigma(U)=E_\sigma(\sum_ju_j)$, and we write $E_\sigma(U)$ for it. With a slight abuse of notation we identify an $N$-tuple with the corresponding configuration.

The class $\mathcal A_g^{\rm seg}$ is not empty. Indeed, let $G_j\in W^{1,2}(\Omega)$ be any extension of $g_j$ and set $\tilde G_j:=\big(G_j-\sum_{k\ne j}|G_k|\big)^+$. At every point at most one of the functions $\tilde G_j$ is positive, and on $\partial\Omega$ one has $\tilde G_j=(g_j-\sum_{k\ne j}g_k)^+=g_j$, because the data are nonnegative and have disjoint supports.

\subsection{Geodesic interpolation and uniqueness}
Recall that a segregated $N$-tuple is the same as a map with values in the star $\Sigma_N=\{te_j:\ t\ge0,\ j=1,\dots,N\}$. With the length distance induced by $\R^N$, $\Sigma_N$ is a metric tree:
\[
d_\Sigma(ae_i,be_j)=|a-b|\ \text{if }i=j,\qquad d_\Sigma(ae_i,be_j)=a+b\ \text{if }i\ne j,
\]
and the geodesic from $ae_i$ to $be_j$, $i\ne j$, goes through the origin. It is convenient to use the functions $\hat u_k:=u_k-\sum_{l\ne k}u_l$, which already appeared in \eqref{eq:ineq}: if $U(x)=ae_i$, then $\hat u_i(x)=a$ and $\hat u_k(x)=-a$ for $k\ne i$, so that $u_k=\hat u_k^+$ and $|\hat u_k|=\sum_lu_l$ for every $k$.

\begin{definition}[Geodesic interpolation]\label{def:geodesic}
For $U,V\in\mathcal A_g^{\rm seg}$ and $\lambda\in[0,1]$ let $W_\lambda=(w_{\lambda,1},\dots,w_{\lambda,N})$ with
\[
w_{\lambda,k}:=\big((1-\lambda)\hat u_k+\lambda\hat v_k\big)^+,\qquad k=1,\dots,N,
\]
and let $d:=d_\Sigma(U,V)$ be the function $x\mapsto d_\Sigma(U(x),V(x))$.
\end{definition}

\begin{lemma}[Geodesic convexity]\label{lem:convexity}
Let $U,V\in\mathcal A_g^{\rm seg}$ and $\lambda\in[0,1]$. Then:
\begin{enumerate}[label=\textup{(\roman*)}]
\item for a.e.\ $x$, $W_\lambda(x)$ is the point of the geodesic of $\Sigma_N$ from $U(x)$ to $V(x)$ at distance $\lambda\,d(x)$ from $U(x)$; in particular $W_0=U$, $W_1=V$, and $W_\lambda\in\mathcal A_g^{\rm seg}$;
\item $d=\max_k|\hat u_k-\hat v_k|$, and $d\in W^{1,2}_0(\Omega)$;
\item almost everywhere in $\Omega$,
\begin{equation}\label{eq:pointwise-convexity}
e_\sigma(W_\lambda)+\lambda(1-\lambda)\,\sigma\nabla d\cdot\nabla d\le(1-\lambda)\,e_\sigma(U)+\lambda\,e_\sigma(V);
\end{equation}
in particular
\begin{equation}\label{eq:convexity}
E_\sigma(W_\lambda)+\lambda(1-\lambda)\int_\Omega\sigma\nabla d\cdot\nabla d\,\d x\le(1-\lambda)E_\sigma(U)+\lambda E_\sigma(V).
\end{equation}
\end{enumerate}
\end{lemma}

\begin{proof}
(i) Let $U(x)=ae_i$ and $V(x)=be_j$, with $a,b\ge0$. If $i=j$, then $(1-\lambda)\hat u_k+\lambda\hat v_k$ equals $(1-\lambda)a+\lambda b$ for $k=i$ and its opposite for $k\ne i$, so $W_\lambda(x)=((1-\lambda)a+\lambda b)e_i$. If $i\ne j$, the same function equals $(1-\lambda)a-\lambda b$ for $k=i$, $\lambda b-(1-\lambda)a$ for $k=j$ and $-(1-\lambda)a-\lambda b\le0$ for the other indices, so $W_\lambda(x)=((1-\lambda)a-\lambda b)e_i$ if $(1-\lambda)a\ge\lambda b$ and $W_\lambda(x)=(\lambda b-(1-\lambda)a)e_j$ otherwise. In both cases $W_\lambda(x)$ is the point described in the statement; in particular at most one component of $W_\lambda(x)$ is positive. Each $w_{\lambda,k}$ belongs to $W^{1,2}(\Omega)$ and is nonnegative, and on $\partial\Omega$ one has $\hat u_k=\hat v_k=g_k-\sum_{l\ne k}g_l$, whence $w_{\lambda,k}=(g_k-\sum_{l\ne k}g_l)^+=g_k$. Thus $W_\lambda\in\mathcal A_g^{\rm seg}$.

(ii) With the same notation, if $i=j$ then $|\hat u_k-\hat v_k|=|a-b|$ for every $k$; if $i\ne j$ then $|\hat u_k-\hat v_k|$ equals $a+b$ for $k\in\{i,j\}$ and $|a-b|\le a+b$ otherwise. In both cases the maximum is $d(x)$. Each $\hat u_k-\hat v_k$ belongs to $W^{1,2}_0(\Omega)$, since $U$ and $V$ have the same trace, and $W^{1,2}_0$ is stable under absolute values and finite maxima.

(iii) We use repeatedly the following standard fact: if $\varphi\in W^{1,1}_\loc(\Omega)$, then $\nabla\varphi=0$ a.e.\ on $\{\varphi=0\}$. Applying it to the finitely many functions $u_l$, $v_l$, $w_{\lambda,l}$, $\hat u_k-\hat v_k$ and $d-|\hat u_k-\hat v_k|$, we find a null set $Z$ such that, for every $x\notin Z$: $\nabla u_l(x)=0$ if $u_l(x)=0$, and similarly for $v_l$ and $w_{\lambda,l}$; and $\nabla d(x)=\nabla|\hat u_k-\hat v_k|(x)$ whenever $d(x)=|\hat u_k-\hat v_k|(x)$. In particular $|\nabla d(x)|=|\nabla(\hat u_k-\hat v_k)(x)|$ whenever $d(x)=|\hat u_k-\hat v_k|(x)$, also when this value is zero. Fix $x\notin Z$ and write $|\xi|_\sigma^2=\sigma(x)\xi\cdot\xi$.

First, $|\nabla\hat u_k(x)|_\sigma^2=e_\sigma(U)(x)$ for every $k$. Indeed, if $U(x)=ae_i$ with $a>0$, then $u_l(x)=0$ for $l\ne i$, so $\nabla u_l(x)=0$ and $\nabla\hat u_k(x)=\pm\nabla u_i(x)$; if $U(x)=0$, all the gradients vanish. The same holds for $V$. Second, by (i) at most one $w_{\lambda,k}(x)$ is positive, so $e_\sigma(W_\lambda)(x)=|\nabla w_{\lambda,k}(x)|^2_\sigma$ if $w_{\lambda,k}(x)>0$, and $e_\sigma(W_\lambda)(x)=0$ if $W_\lambda(x)=0$. Third, the case analysis in (i) and (ii) shows that if $w_{\lambda,k}(x)>0$, then $d(x)=|\hat u_k-\hat v_k|(x)$.

Now choose $k$ as follows: if $W_\lambda(x)\ne0$, let $k$ be the index with $w_{\lambda,k}(x)>0$; otherwise let $k$ be any index with $d(x)=|\hat u_k-\hat v_k|(x)$. Set $p=\nabla\hat u_k(x)$ and $q=\nabla\hat v_k(x)$. Then $|\nabla d(x)|_\sigma=|p-q|_\sigma$, and the identity
\[
(1-\lambda)|p|_\sigma^2+\lambda|q|_\sigma^2-\lambda(1-\lambda)|p-q|_\sigma^2=|(1-\lambda)p+\lambda q|_\sigma^2
\]
shows that the right-hand side of \eqref{eq:pointwise-convexity} minus $\lambda(1-\lambda)|\nabla d|_\sigma^2$ equals $|(1-\lambda)p+\lambda q|^2_\sigma$. If $W_\lambda(x)\ne0$, this is exactly $|\nabla w_{\lambda,k}(x)|_\sigma^2=e_\sigma(W_\lambda)(x)$; otherwise it is nonnegative and $e_\sigma(W_\lambda)(x)=0$. This proves \eqref{eq:pointwise-convexity}, and \eqref{eq:convexity} follows by integration.
\end{proof}

Inequality \eqref{eq:convexity} is the convexity of the energy along geodesic homotopies, which holds for maps with values in nonpositively curved metric spaces \cite{KS93}; $\Sigma_N$ is such a space, being a metric tree. The direct proof above shows that only the fact that $e_\sigma$ is a quadratic form in the gradient is used, so that the anisotropy and the irregularity of $\sigma$ play no role.

\begin{proposition}[Existence and uniqueness of the minimizer]\label{prop:uniqueness}
There is exactly one $U\in\mathcal A_g^{\rm seg}$ such that $E_\sigma(U)=\min_{\mathcal A_g^{\rm seg}}E_\sigma$.
\end{proposition}

\begin{proof}
Existence follows from the direct method. By \eqref{eq:ellipticity}, the fixed trace and the Poincaré inequality, minimizing sequences are bounded in $W^{1,2}(\Omega)^N$; up to subsequences they converge weakly in $W^{1,2}$ and a.e., the constraints defining $\mathcal A_g^{\rm seg}$ are preserved, and $D_\sigma$ is weakly lower semicontinuous, being convex and continuous. Let $U,V$ be two minimizers and $m$ the minimum. By Lemma~\ref{lem:convexity}, $W_{1/2}\in\mathcal A_g^{\rm seg}$ and
\[
m\le E_\sigma(W_{1/2})\le m-\frac14\int_\Omega\sigma\nabla d\cdot\nabla d\,\d x .
\]
Hence $\nabla d=0$ a.e. Since $d\in W^{1,2}_0(\Omega)$ and $\Omega$ is connected, $d=0$, that is, $U=V$ a.e.
\end{proof}

\subsection{\texorpdfstring{$\Gamma$}{Gamma}-convergence of the competing energies}
The system \eqref{eq:system} is the Euler--Lagrange system of
\[
E_{\sigma,\beta}(U)=\sum_j\int_\Omega\sigma\nabla u_j\cdot\nabla u_j\,\d x+\beta\sum_{j<k}\int_\Omega u_j^2u_k^2\,\d x,
\]
which is finite on $W^{1,2}(\Omega)^N$ because $W^{1,2}(\Omega)\subset L^4(\Omega)$ in dimension two. We consider the functionals on $L^2(\Omega;\R^N)$
\[
F_\beta(U):=\begin{cases}E_{\sigma,\beta}(U)&\text{if }U\in\mathcal A_g,\\+\infty&\text{otherwise},\end{cases}\qquad
F_\infty(U):=\begin{cases}E_\sigma(U)&\text{if }U\in\mathcal A_g^{\rm seg},\\+\infty&\text{otherwise}.\end{cases}
\]

\begin{proposition}[$\Gamma$-convergence]\label{prop:gamma}
\

\begin{enumerate}[label=\textup{(\roman*)}]
\item As $\beta\to+\infty$, the functionals $F_\beta$ $\Gamma$-converge to $F_\infty$ in $L^2(\Omega;\R^N)$, and the family $(F_\beta)$ is equicoercive.
\item For every $\beta>0$, $F_\beta$ has a minimizer $U_\beta$, and every minimizer is a weak solution of \eqref{eq:system} with $u_{j,\beta}=g_j$ on $\partial\Omega$.
\item Let $U_\infty$ be the minimizer of Proposition~\ref{prop:uniqueness}. Then, as $\beta\to+\infty$,
\[
U_\beta\to U_\infty\ \text{strongly in }W^{1,2}(\Omega)^N,\qquad \beta\sum_{j<k}\int_\Omega u_{j,\beta}^2u_{k,\beta}^2\,\d x\to0,\qquad \min F_\beta\to E_\sigma(U_\infty).
\]
\end{enumerate}
\end{proposition}

\begin{proof}
(i) Each $F_\beta$ is lower semicontinuous in $L^2$. Let $U^h\to U$ in $L^2$ with $\liminf_hF_\beta(U^h)<\infty$, and pass to a subsequence along which the liminf is a limit. Then $U^h\in\mathcal A_g$ and $D_\sigma(U^h)\ge K^{-1}\sum_j\|\nabla u_j^h\|^2_{L^2}$ is bounded, so $U^h$ is bounded in $W^{1,2}$ (fixed trace and Poincaré inequality). Up to a further subsequence $U^h\rightharpoonup U$ in $W^{1,2}$ and $U^h\to U$ a.e.; the set $\mathcal A_g$ is weakly closed, $D_\sigma$ is weakly lower semicontinuous, and the interaction term is lower semicontinuous by Fatou's lemma. Moreover $F_\beta$ is nondecreasing in $\beta$. For a nondecreasing family of lower semicontinuous functionals the $\Gamma$-limit exists and equals the pointwise supremum \cite[Prop.~5.4]{DM93}. The supremum is $F_\infty$: if $U\in\mathcal A_g^{\rm seg}$ the interaction term vanishes and $F_\beta(U)=E_\sigma(U)$ for every $\beta$; if $U\in\mathcal A_g\setminus\mathcal A_g^{\rm seg}$, then $\int u_j^2u_k^2>0$ for some $j\ne k$ and $F_\beta(U)\to+\infty$; outside $\mathcal A_g$ all functionals are $+\infty$. Equicoercivity follows from $F_\beta\ge D_\sigma$ on $\mathcal A_g$: sublevel sets are bounded in $W^{1,2}$, hence relatively compact in $L^2$ by Rellich's theorem.
\medskip 

(ii) Existence follows from (i) by the direct method. For the Euler--Lagrange system, note that $E_{\sigma,\beta}(|u_1|,\dots,|u_N|)=E_{\sigma,\beta}(u_1,\dots,u_N)$ for every $U\in W^{1,2}(\Omega)^N$, and that the traces $g_j$ are nonnegative. Hence a minimizer of $F_\beta$ also minimizes $E_{\sigma,\beta}$ on the affine space $\{U\in W^{1,2}(\Omega)^N:\ u_j=g_j\text{ on }\partial\Omega\}$, without sign constraint. For $\varphi\in C^\infty_c(\Omega)$ the function $t\mapsto E_{\sigma,\beta}(U_\beta+t\varphi e_j)$ is differentiable, since $W^{1,2}(\Omega)\subset L^p(\Omega)$ for every $p<\infty$, and its derivative at $t=0$ vanishes:
\[
\int_\Omega\sigma\nabla u_{j,\beta}\cdot\nabla\varphi\,\d x+\beta\int_\Omega u_{j,\beta}\sum_{k\ne j}u_{k,\beta}^2\,\varphi\,\d x=0,
\]
which is the weak form of \eqref{eq:system}.
\medskip

(iii) The minimizer $U_\infty$ is admissible for every $F_\beta$, so $F_\beta(U_\beta)\le F_\beta(U_\infty)=E_\sigma(U_\infty)$. In particular $U_\beta$ is bounded in $W^{1,2}$ and $\sum_{j<k}\int u_{j,\beta}^2u_{k,\beta}^2\le E_\sigma(U_\infty)/\beta$. Let $\beta_h\to+\infty$; up to a subsequence $U_{\beta_h}\rightharpoonup U_*$ weakly in $W^{1,2}$ and a.e. By Fatou's lemma $\int u_{j,*}^2u_{k,*}^2=0$, so $U_*\in\mathcal A_g^{\rm seg}$, and
\[
E_\sigma(U_*)\le\liminf_hD_\sigma(U_{\beta_h})\le\limsup_hD_\sigma(U_{\beta_h})\le\limsup_hF_{\beta_h}(U_{\beta_h})\le E_\sigma(U_\infty).
\]
Hence $U_*$ is a minimizer, and $U_*=U_\infty$ by Proposition~\ref{prop:uniqueness}; since the limit does not depend on the subsequence, the whole family converges weakly. All the inequalities above are equalities, so $D_\sigma(U_\beta)\to E_\sigma(U_\infty)=D_\sigma(U_\infty)$ and the interaction term tends to zero. Finally
\begin{align*}
\sum_j&\int_\Omega\sigma\nabla(u_{j,\beta}-u_{j,\infty})\cdot\nabla(u_{j,\beta}-u_{j,\infty})\,\d x\\
&=D_\sigma(U_\beta)-2\sum_j\int_\Omega\sigma\nabla u_{j,\beta}\cdot\nabla u_{j,\infty}\,\d x+D_\sigma(U_\infty)\to0,
\end{align*}
by weak convergence, and \eqref{eq:ellipticity} gives strong convergence of the gradients; strong convergence in $L^2$ follows from the Poincaré inequality, since $u_{j,\beta}-u_{j,\infty}\in W^{1,2}_0(\Omega)$.
\end{proof}

\begin{remark}\label{rem:gamma-comments}
By Lemma~\ref{lem:minimizers}, the limit $U_\infty$ satisfies the differential inequalities \eqref{eq:ineq}, and it is stationary under the assumptions of Corollaries~\ref{thm:A}--\ref{thm:C}, by Proposition~\ref{prop:automatic}. The labelling of the species is the one inherited from the competing system: $u_{j,\infty}$ is the limit of $u_{j,\beta}$.
\end{remark}

\noindent\textbf{Declaration of AI usage. } The authors acknowledge  
the use of AI tools in the preparation of this manuscript. These tools
were used to revise the text and improve its exposition. The fundamental 
mathematical ideas and results are the work of the authors.

\bigskip

Eugenio Montefusco \\
Dipartimento di Matematica G. Castelnuovo \\
Sapienza Università di Roma\\
Piazzale Aldo Moro 5 - 00185 Roma Italy \\
eugenio.montefusco@uniroma1.it \\ ORCID:  0000-0002-2625-9120
\bigskip

Vincenzo Nesi \\
Independent Researcher, Rome, Italy. \\
Mailing address: c/o E. Montefusco, at the address above \\
ORCID: 0000-0002-3435-3950
\bigskip

Emanuele Spadaro \\
Dipartimento di Matematica G. Castelnuovo \\ 
Sapienza Università di Roma\\
Piazzale Aldo Moro 5 - 00185 Roma Italy \\
emanuele.spadaro@uniroma1.it \\ ORCID: 0000-0003-2257-1958

\end{document}